\documentclass[axioms,article,accept,moreauthors]{Definitions/mdpi} 
\firstpage{1} 
\pubvolume{1}
\issuenum{1}
\articlenumber{0}
\pubyear{2026}
\copyrightyear{2026}
\externaleditor{~} 
\datereceived{11 November 2026} 
\daterevised{9 December 2026} 
\dateaccepted{11 December 2026} 
\datepublished{ } 
\makeatletter
\renewcommand{\maketag@@@}[1]{\hbox{\m@th\normalsize\normalfont#1}}
\makeatother

\Title{Extremal Euler Sombor Indices
of Graphs with Fixed Chromatic Number and Catacondensed Hexagonal Systems}

\Author{{Junming} 
 {Hu} 
 \orcidA{}, Chunlei Xu \orcidB{} and Guanru Li *\orcidC{}}

\AuthorNames{Junming Hu, Chunlei Xu and Guanru Li}

\address[1]{%
College of Mathematics Science, {Inner} 
 {Mongolia} 
 Minzu University, Tongliao, 028000, P. R. China\\
 hujunming@stu.imun.edu.cn (J.H.); xuchunlei@imun.edu.cn (C.X.)}

\corres{\hangafter=1 \hangindent=1.05em \hspace{-0.82em}
Correspondence: liguanru@imun.edu.cn}

\abstract{The Euler Sombor index is a vertex-degree-based graph invariant, defined as the sum of the weights $\sqrt{d_G(u)^2+d_G(v)^2+d_G(u)d_G(v)}$ for all adjacent vertex pairs, i.e., all edges $uv$ of the underlying graph $G$, where $d_G(u)$ denotes the degree of vertex $u$ in $G$. This paper identifies the maximum Euler Sombor index of multipartite graphs. Furthermore, it carries out targeted expansion and in-depth analysis on the Euler Sombor index, with a particular focus on investigating the relevant theorems and properties of catacondensed hexagonal systems based on this index.}


\begin{document}





\section{Introduction}

Topological indices are essential numerical descriptors extracted from the topological structure of molecules. Through rigorous mathematical computations, they encode key structural connectivity information, including atom types, chemical bonds, and spatial configurations, into discrete numerical values. By converting abstract molecular topological structures into quantifiable numerical parameters, such indices construct a critical quantitative bridge between graph topology and molecular properties or biological activities. This methodological framework fulfills the fundamental demand for quantitative analysis of structure--property relationships across chemistry, pharmacology, and environmental science. Driven by structural results, the research field of topological indices continues to produce influential and groundbreaking findings.
The Sombor index, a typical vertex-degree-based graph invariant, was first proposed by Gutman \cite{G} in 2021, with its formal definition given by
\begin{align}
SO=SO(G)=\sum_{uv\in E(G)} \sqrt{d_G(u)^2+d_G(v)^2},\nonumber
\end{align}
where \(G\) denotes a simple graph with vertex set \(V(G)\) and edge set \(E(G)\), and \(d_G(u)\), \(d_G(v)\) represent the degrees of vertices \(u\) and \(v\), respectively. Since its proposal, the Sombor index has garnered extensive research attention. As summarized in \cite{LYH}, its mathematical properties and practical applications in chemistry and other interdisciplinary fields have been systematically explored. Recent advances on the Sombor index can be referred to~\cite{D,GHH,HX,MRO,XL,ZLM}, while a comprehensive literature survey is available in \cite{LGY}.

In 2024, Gutman \cite{g} further put forward the Euler Sombor index, motivated by Euler's 1773 approximate formula for the circumference of an ellipse. The definition of the Euler Sombor index is formulated as
\begin{align}
{EU}=EU(G)=\sum_{uv\in E(G)} \sqrt{d_G(u)^2+d_G(v)^2+d_G(u)d_G(v)}.\nonumber
\end{align}
{Several} 
 scholars have compared the classical Sombor index and the Euler Sombor index in~\cite{KSU}, and the intrinsic correlation between these two indices were systematically explored in~\cite{g}. In 2025, Gutman \cite{GKKR} extended the framework and proposed a variable Euler Sombor index, defined as
\begin{align}    EU(\lambda,G)=\sum_{uv\in E(G)} \sqrt{d_G(u)^2+d_G(v)^2+\lambda d_G(u)d_G(v)},\nonumber
\end{align}
{$\lambda(\geq -2)$ is real number},
along with a rigorous establishment of its fundamental mathematical properties. These properties include approximate computational schemes for $EU(\lambda,G)$, as well as bounds expressed in terms of the minimum degree, maximum degree, order, and size of several graph products. Other indices related to the Sombor index are discussed in~\cite{XDB,Sultan33,XDLL,XHBDS,ADF,SRKK,Das1,DASALI1,KCDJJ,das22trees,DGA}.

The remainder of this paper is organized as follows: In Section \ref{section2}, we first derive a new strict inequality for the Euler Sombor index of complete multipartite graphs by implementing a balancing transformation on the cardinalities of their partition sets. Building on this newly established inequality, we further obtain a closed-form sharp upper bound for the Euler Sombor index over all connected graphs with prescribed order and chromatic number. Moreover, we rigorously prove that the corresponding extremal graph is uniquely determined up to isomorphism among all connected graphs with fixed order and chromatic number. In Section \ref{section3}, based on the general ordering framework in \cite{RRS}, we establish a parameter-dependent ordering of catacondensed hexagonal systems with respect to the generalized Euler Sombor index. We further apply the structural results recalled in \cite{LYHT} to derive sharp bounds for the classical Euler Sombor index and show that the corresponding extremal structures coincide with those for the classical Sombor index.

\section{Extremal Values of \boldmath{\textbf{$EU$}} for Connected Graphs with Certain Chromatic~Number}\label{section2}
Let $\Omega(n,t)$ denote connected graphs of order $n$ with chromatic number $t$, where $t\geq 2$. The \emph{Tur\'an graph} $T_n(t)$ is the complete $t$-partite graph of order $n$ with partition sets of nearly equal size. Obviously, if $t=n$, then $\Omega(n,t)=\{K_n\}$. Write $n=p\,t+r$, where $p=\lfloor\frac{n}{t}\rfloor$ and $0\leq r<t$. Let $n_1,n_2,\ldots,n_t$ be positive integers such that $\sum_{i=1}^t\,n_i=n$. Denote by $K(n_1,n_2,\ldots,n_t)$ a complete $t$-partite graph of order $n$ whose partition sets are of size $n_1,n_2,\ldots,n_t$, respectively. We derive an upper bound on $EU$ for $G\in\Omega(n,t)$ and characterize its extremal graphs. 

\begin{Lemma}\label{lemma2.1}
Let $K(n_1,n_2,\ldots,n_t)$ be the complete $t$-partite graph defined above. If $n_i - n_j \geq 2$  and $t\geq 2$, then
\begin{align}
EU(K(n_1,\ldots,n_i,\ldots,n_j,\ldots,n_t))
<
EU(K(n_1,\ldots,n_i-1,\ldots,n_j+1,\ldots,n_t)).\nonumber
\end{align}
\end{Lemma}

\begin{proof}
By relabelling the parts, assume $n_1-n_2\geq 2$ and $t\geq 2$. This lemma can be proved if we can prove the following inequality:
\begin{align}
EU(K(n_1,n_2,\ldots,n_t))<EU(K(n_1-1,n_2+1,\ldots,n_t)).\nonumber
\end{align}
By the definition of $EU$, we have
{\small\begin{adjustwidth}{-\extralength}{-2cm}
\begin{align}
&~~~~EU(K(n_1,n_2,\ldots,n_t))\nonumber\\[2mm]
&=\sum_{1\leq i< j\leq t}\,n_in_j\sqrt{(n-n_i)^2+(n-n_j)^2+(n-n_i)(n-n_j)}\nonumber\\[2mm]
&=\sum_{3\leq i<j\leq t}\,n_in_j\sqrt{(n-n_i)^2+(n-n_j)^2+(n-n_i)(n-n_j)}+n_1n_2\sqrt{(n-n_1)^2+(n-n_2)^2+(n-n_1)(n-n_2)}\nonumber\\[2mm]
&~~~~+\sum_{i=3}^t\,n_1n_i\sqrt{(n-n_1)^2+(n-n_i)^2+(n-n_1)(n-n_i)}+\sum_{i=3}^t\, n_2n_i\sqrt{(n-n_2)^2+(n-n_i)^2+(n-n_2)(n-n_i)}.\nonumber
\end{align}
\end{adjustwidth}}
Using $n_1-n_2\geq 2$, we have
{\small\begin{adjustwidth}{-\extralength}{-0.25cm}
\begin{align}
&~~~~EU(K(n_1-1,n_2+1,n_3,\ldots,n_t))-EU(K(n_1,n_2,\ldots,n_t))\nonumber\\[2mm]
&=(n_1-1)(n_2+1)\sqrt{\left(n-n_1+1\right )^2+\left(n-n_2-1\right)^2+\left(n-n_1+1\right)\left(n-n_2-1\right)}\nonumber\\[2mm]
&~~~~-n_1n_2\sqrt{(n-n_1)^2+(n-n_2)^2+(n-n_1)(n-n_2)}\nonumber\\[2mm]
&~~~~+\sum_{i=3}^t\,(n_1-1)n_i\sqrt{(n-n_1+1)^2+(n-n_i)^2+(n-n_1+1)(n-n_i)}\nonumber\\[2mm]
&~~~~-\sum_{i=3}^t\,n_1n_i\sqrt{(n-n_1)^2+(n-n_i)^2+(n-n_1)(n-n_i)}\nonumber\\[2mm]
&~~~~+\sum_{i=3}^t\,(n_2+1)n_i\sqrt{(n-n_2-1)^2+(n-n_i)^2+(n-n_2-1)(n-n_i)}\nonumber\\[2mm]
&~~~~-\sum_{i=3}^t\,n_2n_i\sqrt{(n-n_2)^2+(n-n_i)^2+(n-n_2)(n-n_i)}.\nonumber\\[2mm]
&=(n_1-1)(n_2+1)\sqrt{\left(n-n_1+1\right )^2+\left(n-n_2-1\right)^2+\left(n-n_1+1\right)\left(n-n_2-1\right)}\label{1111}\\[2mm]
&~~~~-n_1n_2\sqrt{(n-n_1)^2+(n-n_2)^2+(n-n_1)(n-n_2)}\nonumber\\[2mm]
&~~~~+\sum_{i=3}^t\,n_1n_i\left[\sqrt{(n-n_1+1)^2+(n-n_i)^2+(n-n_1+1)(n-n_i)}-\sqrt{(n-n_1)^2+(n-n_i)^2+(n-n_1)(n-n_i)}\right]\nonumber\\[2mm]
&~~~~+\sum_{i=3}^t\,n_2n_i\left[\sqrt{(n-n_2-1)^2+(n-n_i)^2+(n-n_2-1)(n-n_i)}-\sqrt{(n-n_2)^2+(n-n_i)^2+(n-n_2)(n-n_i)}\right]\nonumber\\[2mm]
&~~~~+\sum_{i=3}^t\,n_i\left[\sqrt{(n-n_2-1)^2+(n-n_i)^2+(n-n_2-1)(n-n_i)}-\sqrt{(n-n_1+1)^2+(n-n_i)^2+(n-n_1+1)(n-n_i)}\right]\nonumber
\end{align}
\end{adjustwidth}}

\vspace{2mm}

\noindent
{\bf{ Claim 1.} 
}\label{xuclaim1}
\begin{align}
&~~~~(n_1-1)(n_2+1)\sqrt{\left(n-n_1+1\right )^2+\left(n-n_2-1\right)^2+\left(n-n_1+1\right)\left(n-n_2-1\right)}\nonumber\\[2mm]
&>n_1n_2\sqrt{(n-n_1)^2+(n-n_2)^2+(n-n_1)(n-n_2)}\nonumber
\end{align}

\vspace{2mm}
%

\begin{proof}[Proof of Claim 1]
 Since $n_1-n_2\geq 2$ and $n\geq n_1+n_2$, it follows that 
\begin{align}
&\left(n-n_2-1\right)^2\geq (n_1-1)^2\geq (n_1-1)(n_2+1)=n_1n_2+n_1-n_2-1>n_1n_2.\nonumber
\end{align}
Therefore,
$$(n-n_2-1)^2+(n-n_1+1)^2+(n-n_2-1)(n-n_1+1)>n_1n_2,$$
\begin{align}
&\Longrightarrow \frac{2\,(n_1-n_2-1)}{n_1n_2}>\frac{2\,(n_1-n_2-1)}{(n-n_1+1)^2+(n-n_2-1)^2+(n-n_2-1)(n-n_1+1)}\nonumber\\[2mm]
&\Longrightarrow 1+\frac{2\,(n_1-n_2-1)}{n_1n_2}>\frac{(n-n_1)^2+(n-n_2)^2+(n-n_1)(n-n_2)+n_1-n_2-1}{(n-n_1+1)^2+(n-n_2-1)^2+(n-n_1+1)(n-n_2-1)}\nonumber\\[2mm]
&\Longrightarrow 1+\frac{2\,(n_1-n_2-1)}{n_1n_2}>\frac{(n-n_1)^2+(n-n_2)^2+(n-n_1)(n-n_2)}{(n-n_1+1)^2+(n-n_2-1)^2+(n-n_1+1)(n-n_2-1)}\nonumber\\[2mm]
&\Longrightarrow \left(1+\frac{n_1-n_2-1}{n_1n_2}\right)^2>\frac{(n-n_1)^2+(n-n_2)^2+(n-n_1)(n-n_2)}{(n-n_1+1)^2+(n-n_2-1)^2+(n-n_1+1)(n-n_2-1)}\nonumber\\[2mm]
&\Longrightarrow \left(\frac{n_1n_2+n_1-n_2-1}{n_1n_2}\right)^2>\frac{(n-n_1)^2+(n-n_2)^2+(n-n_1)(n-n_2)}{(n-n_1+1)^2+(n-n_2-1)^2+(n-n_1+1)(n-n_2-1)}\nonumber
\end{align}
We finish the proof of {\bf {Claim 1}}. 
\end{proof}

\vspace{2mm}

\noindent
{\bf {Claim 2.}}\label{xuclaim2} 
For $3\leq i\leq t$,
\begin{adjustwidth}{-\extralength}{-2cm}
\begin{align}
&~~~~n_1\left[\sqrt{(n-n_1+1)^2+(n-n_i)^2+(n-n_1+1)(n-n_i)}-\sqrt{(n-n_1)^2+(n-n_i)^2+(n-n_1)(n-n_i)}\right]\nonumber\\[2mm]
&>n_2\left[\sqrt{(n-n_2)^2+(n-n_i)^2+(n-n_2)(n-n_i)}-\sqrt{(n-n_2-1)^2+(n-n_i)^2+(n-n_2-1)(n-n_i)}\right].\nonumber
\end{align}
\end{adjustwidth}

\vspace{2mm}

\begin{proof}[Proof of Claim 2]
Since $n_1-n_2\geq 2$, it follows that 
\begin{align}
&2\,(n_1-n_2)(n-n_1-n_2)+n_1+n_2>0 \nonumber \\[2mm]
\Longrightarrow ~~~~ &
2\,n_1(n-n_1-n_2)-2\,n_2(n-n_1-n_2)+n_1+n_2>0\nonumber\\[2mm]
\Longrightarrow ~~~~ & 2\,n_1(n-n_1)-2\,n_1n_2-2\,n_2(n-n_2)+2\,n_1n_2 +n_1+n_2 >0 \nonumber \\[2mm]
\Longrightarrow ~~~~ & 2\,n_1(n-n_1)+n_1 > 2\,n_2(n-n_2)-n_2 \nonumber \\[2mm]
\Longrightarrow ~~~~ & n_1\left[2\,(n-n_1)+1\right]+n_1(n-n_i)>n_2\left[2\,(n-n_2)-1\right]+n_2(n-n_i). \nonumber
\end{align}
Furthermore,
\begin{adjustwidth}{-\extralength}{-1.5cm}
\begin{align}
\sqrt{(n-n_1+1)^2+(n-n_i)^2+(n-n_1+1)(n-n_i)}\leq \sqrt{(n-n_2-1)^2+(n-n_i)^2+(n-n_2-1)(n-n_i)}\nonumber
\end{align}
\end{adjustwidth}
and
\begin{adjustwidth}{-\extralength}{-3.5cm}
\begin{align}
\sqrt{(n-n_1)^2+(n-n_i)^2+(n-n_1)(n-n_i)}<\sqrt{(n-n_2)^2+(n-n_i)^2+(n-n_2)(n-n_i)}.\nonumber
\end{align}
\end{adjustwidth}
Then
\begin{adjustwidth}{-\extralength}{-2cm}
\begin{align}
&~~~~\sqrt{(n-n_1+1)^2+(n-n_i)^2+(n-n_1+1)(n-n_i)}+\sqrt{(n-n_1)^2+(n-n_i)^2+(n-n_1)(n-n_i)}\nonumber\\[2mm]
&<\sqrt{(n-n_2-1)^2+(n-n_i)^2+(n-n_2-1)(n-n_i)}+\sqrt{(n-n_2)^2+(n-n_i)^2+(n-n_2)(n-n_i)}.\nonumber    
\end{align}
\end{adjustwidth}
Using the above results, we have
\begin{adjustwidth}{-\extralength}{-2cm}
\begin{align}
&~~~~\frac{n_1\left[2(n-n_1)+1\right]+n_1(n-n_i)}{\sqrt{(n-n_1+1)^2+(n-n_i)^2+(n-n_1+1)(n-n_i)}+\sqrt{(n-n_1)^2+(n-n_i)^2+(n-n_1)(n-n_i)}}\nonumber\\[2mm]
&>\frac{n_2\left[2(n-n_2)-1\right]+n_2(n-n_i)}{\sqrt{(n-n_2)^2+(n-n_i)^2+(n-n_2)(n-n_i)}+\sqrt{(n-n_2-1)^2+(n-n_i)^2+(n-n_2-1)(n-n_i)}},\nonumber
\end{align}
\end{adjustwidth}
that is,
\begin{adjustwidth}{-\extralength}{-2cm}
\begin{align}
&~~~~\frac{n_1\left[(n-n_1+1)^2+(n-n_i)^2+(n-n_1+1)(n-n_i)-(n-n_1)^2-(n-n_i)^2-(n-n_1)(n-n_i)\right]}{\sqrt{(n-n_1+1)^2+(n-n_i)^2+(n-n_1+1)(n-n_i)}+\sqrt{(n-n_1)^2+(n-n_i)^2+(n-n_1)(n-n_i)}}\nonumber\\[2mm]
&>\frac{n_2\left[(n-n_2)^2+(n-n_i)^2+(n-n_2)(n-n_i)-(n-n_2-1)^2-(n-n_i)^2-(n-n_2-1)(n-n_i)\right]}{\sqrt{(n-n_2)^2+(n-n_i)^2+(n-n_2)(n-n_i)}+\sqrt{(n-n_2-1)^2+(n-n_i)^2+(n-n_2-1)(n-n_i)}},\nonumber
\end{align}
\end{adjustwidth}
which finishes the proof of {\bf {Claim 2}}.
\end{proof}

\vspace{2mm}

Since $n_1-n_2\geq 2$, it follows that $n-n_2-1\geq n-n_1+1$. Hence, for $3\leq i\leq t$,  
\begin{adjustwidth}{-\extralength}{-2cm}
\begin{align}
\sqrt{(n-n_2-1)^2+(n-n_i)^2+(n-n_2-1)(n-n_i)}\geq \sqrt{(n-n_1+1)^2+(n-n_i)^2+(n-n_1+1)(n-n_i)}.\nonumber
\end{align}
\end{adjustwidth}
Combining this inequality with {\bf Claims 1} and {\bf 2}, from (\ref{1111}), we obtain
\begin{align}
EU(K(n_1,n_2,n_3,\ldots,n_t))<EU(K(n_1-1,n_2+1,n_3,\ldots,n_t)).\nonumber
\end{align}
This completes the proof of the lemma.
\end{proof}

As a consequence of Lemma \ref{lemma2.1}, we can determine the extremal values of $EU$ for complete multipartite graphs.

\begin{Theorem}\label{theorem2.2}
Let integers $n,t$ satisfy $n\ge t\ge 2$. Write $n = p\,t + r$, where $p=\lfloor n/t\rfloor$ and $0\leq r<t$.
For any graph $G\in \Omega(n,t)$,
\begin{align}
EU(G)
&\leq \binom{r}{2}\left\lceil\frac{n}{t}\right\rceil^{2}\sqrt{3}\left(n-\left\lceil\frac{n}{t}\right\rceil\right)\nonumber\\[2mm]
&\quad + r(t-r)\left\lceil\frac{n}{t}\right\rceil\left\lfloor\frac{n}{t}\right\rfloor
\sqrt{\left(n-\Big\lceil\frac{n}{t}\Big\rceil\right)^2
+\left(n-\Big\lfloor\frac{n}{t}\Big\rfloor\right)^2
+\left(n-\Big\lceil\frac{n}{t}\Big\rceil\right)\left(n-\Big\lfloor\frac{n}{t}\Big\rfloor\right)}\nonumber\\[2mm]
&\quad + \binom{t-r}{2}\left\lfloor\frac{n}{t}\right\rfloor^{2}\sqrt{3}\left(n-\left\lfloor\frac{n}{t}\right\rfloor\right)\nonumber
\end{align}
with equality if and only if $G\cong T_n(t)$.
\end{Theorem}

\begin{proof}
From the definition of chromatic number, for any graph $G\in\Omega(n,t)$, there exist $t$ color classes, each being an independent set. Suppose the sizes of these $t$ color classes are $n_1,n_2,\ldots,n_t$, respectively.
From the definition of $EU$, 
{adding a missing edge increases the degrees
of its two endpoints, does not decrease the weight of any
existing edge, and introduces a strictly positive new edge
weight. Therefore,}
 if $uv\notin E(G)$, then $EU(G+uv)>EU(G)$. Since every edge of $G$ is an edge of the complete $t$-partite graph $K(n_1,n_2,\ldots,n_t)$, it follows that $EU(G)\leq EU\big(K(n_1,n_2,\ldots,n_t)\big)$,
where equality holds if and only if $G\cong K(n_1,n_2,\ldots,n_t)$.
We now consider the family of complete $t$-partite graphs of order $n$. By repeatedly applying Lemma \ref{lemma2.1} whenever two parts satisfy $n_i-n_j\ge 2$, we obtain
$EU\big(K(n_1,n_2,\ldots,n_t)\big)\leq EU\big(T_n(t)\big)$,
where equality holds if and only if \mbox{$K(n_1,n_2,\ldots,n_t)\cong T_n(t)$}.

Combining the two inequalities above yields $EU(G)\leq EU(T_n(t))$, with equality if and only if $G\cong T_n(t)$.
The Euler Sombor index of the Tur\'an graph $T_n(t)$ is given by
\begin{align}
EU(T_n(t))
&=\binom{r}{2}\left\lceil\frac{n}{t}\right\rceil^{2}\sqrt{3}\left(n-\left\lceil\frac{n}{t}\right\rceil\right)\nonumber\\[2mm]
&\quad + r(t-r)\left\lceil\frac{n}{t}\right\rceil\left\lfloor\frac{n}{t}\right\rfloor
\sqrt{\left(n-\Big\lceil\frac{n}{t}\Big\rceil\right)^2
+\left(n-\Big\lfloor\frac{n}{t}\Big\rfloor\right)^2
+\left(n-\Big\lceil\frac{n}{t}\Big\rceil\right)\left(n-\Big\lfloor\frac{n}{t}\Big\rfloor\right)}\nonumber\\[2mm]
&\quad + \binom{t-r}{2}\left\lfloor\frac{n}{t}\right\rfloor^{2}\sqrt{3}\left(n-\left\lfloor\frac{n}{t}\right\rfloor\right).\nonumber
\end{align}
We finish the proof of this theorem.
\end{proof}
In light of Theorem \ref{theorem2.2} and the fact $EU(G+uv)>EU(G)$ for $uv\notin E(G)$, if a multipartite graph has the maximum $EU$ value, this graph must be isomorphic to some complete multipartite graph. Hence, we have the following corollary.

\begin{Corollary}\label{corollary2.1}
Let integers $n,t$ satisfy $n\geq t\geq 2$. Write $n = p\,t + r$, where $p=\lfloor n/t\rfloor$ and $0\leq r<t$.
If $G$ is a complete $t$-partite graph of order $n$ with partition sizes $n_1,n_2,\dots,n_t$, then
\begin{align}
EU(G)
&\le \binom{r}{2}\left\lceil\frac{n}{t}\right\rceil^{2}\sqrt{3}\left(n-\left\lceil\frac{n}{t}\right\rceil\right)\nonumber\\[2mm]
&\quad + r(t-r)\left\lceil\frac{n}{t}\right\rceil\left\lfloor\frac{n}{t}\right\rfloor
\sqrt{\left(n-\Big\lceil\frac{n}{t}\Big\rceil\right)^2
+\left(n-\Big\lfloor\frac{n}{t}\Big\rfloor\right)^2
+\left(n-\Big\lceil\frac{n}{t}\Big\rceil\right)\left(n-\Big\lfloor\frac{n}{t}\Big\rfloor\right)}\nonumber\\[2mm]
&\quad + \binom{t-r}{2}\left\lfloor\frac{n}{t}\right\rfloor^{2}\sqrt{3}\left(n-\left\lfloor\frac{n}{t}\right\rfloor\right).\nonumber
\end{align}
Equality holds if and only if
$G\cong K\Big(\underbrace{\lceil n/t\rceil,\ldots,\lceil n/t\rceil}_{r},\underbrace{\lfloor n/t\rfloor,\ldots,\lfloor n/t\rfloor}_{t-r}\Big)$,
i.e., $G$ is isomorphic to the Turán graph $T_n(t)$.
\end{Corollary}

\section{Euler Sombor Index and Its Generalization for Catacondensed Hexagonal Systems}\label{section3}
\begin{figure}[H]

\begin{tikzpicture}[scale=0.4, every node/.style={circle, draw, fill=black!50, inner sep=1pt}]
  \node (v) at (0,0) {};
  \node (e0) at (0,-1) {};
  \node (e1) at ({sqrt(3)}, 0) {};
  \node (e2) at ({sqrt(3)}, -1) {};
  \node (e3) at ({sqrt(3)/2}, 1/2) {};
  \node (e4) at ({sqrt(3)/2}, -3/2) {};
  \node (e5) at (-{sqrt(3)/2}, 3/2) {};
  \node (e6) at (-{sqrt(3)/2}, 1/2) {};
  \node (e7) at ({sqrt(3)/2}, 3/2) {};
  \node (e8) at (0, 2) {};
   \node (e9) at (-{sqrt(3)/2}, -5/2) {};
  \node (e10) at ({sqrt(3)/2}, -5/2) {};
  \node (e11) at (-{sqrt(3)/2}, -3/2) {};
  \node (e12) at (0, -3) {};
  \node (e13) at (0, -4) {};
  \node (e14) at (-{sqrt(3)}, -4) {};
  \node (e15) at (-{sqrt(3)}, -3) {};
  \node (e16) at (-{sqrt(3)/2}, -9/2) {};
  \node (e17) at (-{sqrt(27)/2},-5/2) {};
  \node (e18) at (-{sqrt(12)},-3) {};
  \node (e19) at (-{sqrt(12)},-4) {};
  \node (e20) at (-{sqrt(27)/2},-9/2) {};
  \node (e21) at ({sqrt(27)/2},1/2) {};
  \node (e22) at ({sqrt(12)},0) {};
  \node (e23) at ({sqrt(12)},-1) {};
  \node (e24) at ({sqrt(27)/2},-3/2) {};
   \node (e25) at ({sqrt(27)/2},-5/2) {};
  \node (e26) at ({sqrt(75)/2},-5/2) {};
  \node (e27) at ({sqrt(75)/2},-3/2) {};
  \node (e28) at ({sqrt(12)},-3) {};
   \node (e29) at ({sqrt(27)}, -1) {};
  \node (e30) at ({sqrt(147)/2},-3/2) {};
  \node (e31) at ({sqrt(147)/2}, -5/2) {};
  \node (e32) at ({sqrt(27)}, -3) {};
   \node (e33) at ({sqrt(27)}, -4) {};
  \node (e34) at ({sqrt(48)},-4) {};
  \node (e35) at ({sqrt(48)}, -3) {};
  \node (e36) at ({sqrt(147)/2}, -9/2) {};
   \node (e37) at ({sqrt(27)}, 0) {};
  \node (e38) at ({sqrt(147)/2},1/2) {};
  \node (e39) at ({sqrt(48)}, 0) {};
  \node (e40) at ({sqrt(48)}, -1) {};
   \node (e41) at ({sqrt(243)/2}, 3/2) {};
  \node (e42) at ({sqrt(147)/2},3/2) {};
  \node (e43) at ({sqrt(48)}, 2) {};
  \node (e44) at ({sqrt(243)/2}, 1/2) {};
  \node (e45) at (0, 3) {};
  \node (e46) at ({sqrt(3)},3) {};
  \node (e47) at ({sqrt(3)/2},7/2) {};
  \node (e48) at ({sqrt(3)},2) {};
  \node (e49) at ({sqrt(27)/2},3/2) {};
  \node (e50) at ({sqrt(12)},2) {};
  \node (e51) at ({sqrt(75)/2},3/2) {};
  \node (e52) at ({sqrt(75)/2},1/2) {};

  \draw (v) -- (e0);
  \draw (v) -- (e3);
  \draw (e3) -- (e1);
  \draw (e1) -- (e2);
  \draw (e2) -- (e4);
  \draw (e4) -- (e0);
  \draw (v) -- (e6);
  \draw (e6) -- (e5);
  \draw (e5) -- (e8);
  \draw (e8) -- (e7);
  \draw (e7) -- (e3);
  \draw (e0) -- (e11);
  \draw (e11) -- (e9);
  \draw (e9) -- (e12);
  \draw (e12) -- (e10);
  \draw (e10) -- (e4);
  \draw (e9) -- (e15);
  \draw (e15) -- (e14);
  \draw (e14) -- (e16);
  \draw (e16) -- (e13);
  \draw (e13) -- (e12);
  \draw (e15) -- (e17);
  \draw (e17) -- (e18);
  \draw (e18) -- (e19);
  \draw (e19) -- (e20);
  \draw (e20) -- (e14);
  \draw (e1) -- (e21);
  \draw (e21) -- (e22);
  \draw (e22) -- (e23);
  \draw (e23) -- (e24);
  \draw (e24) -- (e2);
  \draw (e24) -- (e25);
  \draw (e25) -- (e28);
  \draw (e28) -- (e26);
  \draw (e26) -- (e27);
  \draw (e27) -- (e23);
  \draw (e27) -- (e29);
  \draw (e29) -- (e30);
  \draw (e30) -- (e31);
  \draw (e31) -- (e32);
  \draw (e32) -- (e26);
  \draw (e32) -- (e33);
  \draw (e33) -- (e36);
  \draw (e36) -- (e34);
  \draw (e34) -- (e35);
  \draw (e35) -- (e31);
  \draw (e29) -- (e37);
  \draw (e37) -- (e38);
  \draw (e38) -- (e39);
  \draw (e39) -- (e40);
  \draw (e40) -- (e30);
  \draw (e38) -- (e42);
  \draw (e42) -- (e43);
  \draw (e43) -- (e41);
  \draw (e41) -- (e44);
  \draw (e44) -- (e39);
  \draw (e45) -- (e47);
  \draw (e47) -- (e46);
  \draw (e46) -- (e48);
  \draw (e48) -- (e7);
  \draw (e45) -- (e8);
  \draw (e49) -- (e50);
  \draw (e50) -- (e51);
  \draw (e51) -- (e52);
  \draw (e52) -- (e22);
  \draw (e49) -- (e21);
  
  \node[draw=none, fill=none] at (-{sqrt(27)/2},-7/2) {$L_1$};
  \node[draw=none, fill=none] at ({sqrt(147)/2},-7/2) {$L_1$};
  \node[draw=none, fill=none] at ({sqrt(3)/2},5/2) {$L_1$};
  \node[draw=none, fill=none] at ({sqrt(48)},1) {$L_1$};  
  \node[draw=none, fill=none] at ({sqrt(12)},1) {$L_1$}; 
  \node[draw=none, fill=none] at (-{sqrt(3)/2},-7/2) {$A_2$}; 
  \node[draw=none, fill=none] at ({sqrt(12)},-2) {$A_2$};  
  \node[draw=none, fill=none] at (0,1) {$A_2$};    
  \node[draw=none, fill=none] at (0,-2) {$L_2$};  
  \node[draw=none, fill=none] at ({sqrt(147)/2},-1/2) {$L_2$}; 
  \node[draw=none, fill=none] at ({sqrt(3)/2},-1/2) {$A_3$}; 
  \node[draw=none, fill=none] at ({sqrt(27)},-2) {$A_3$};
  \node[draw=none, fill=none] at ({sqrt(27)/2},-1/2) {$A_3$}; 
  \node[draw=none, fill=none] at (-1/2,5/2) {$\searrow$};
  \node[draw=none, fill=none] at (-1.1,3) {{\footnotesize$\textup{fissure}$}};
  \node[draw=none, fill=none] at (-1/2,-1/2) {$\longrightarrow$};
  \node[draw=none, fill=none] at (-3/2,-1/2) {{\footnotesize$\textup{bay}$}};
  \node[draw=none, fill=none] at (1.75,-1.5) {$\uparrow $};
  \node[draw=none, fill=none] at (1.75,-2) {{\footnotesize$\textup{cove}$}};  
 \node[draw=none, fill=none] at (1.75,0.5) {$\swarrow$};
  \node[draw=none, fill=none] at (1.8,1) {{\footnotesize$\textup{fjord}$}};  
  \node[draw=none, fill=none] at (2,-5) {$H$};  
  \node (u) at (9,-2) {};
  \node (t0) at (11,-2) {};
  \node (t1) at (12,-1) {};
  \node (t2) at (13, 0) {};
  \node (t3) at (12, 1) {};
  \node (t4) at (13, 2) {};
  \node (t5) at (14, 0) {};
  \node (t6) at (15, 1) {};
  \node (t7) at (15, -1) {};
  \node (t8) at (16, -1) {};
  \node (t9) at (17, 0) {}; 
  \node (t10) at (18, 1) {}; 
  \node (t11) at (17, -2) {};

  \draw (u) -- (t0);
  \draw (t0) -- (t1);
  \draw (t1) -- (t2);
  \draw (t1) -- (t2);
  \draw (t2) -- (t3);
  \draw (t3) -- (t4);
  \draw (t2) -- (t5);
  \draw (t5) -- (t6);
  \draw (t5) -- (t7);
  \draw (t7) -- (t8);
  \draw (t8) -- (t9);
  \draw (t9) -- (t10);
  \draw (t8) -- (t11);

  \node[draw=none, fill=none] at (14,-5) {$ID(H)$};
\end{tikzpicture}
\caption{Graphs $H$ and $ID(H)$.}\label{figure1}
\end{figure}
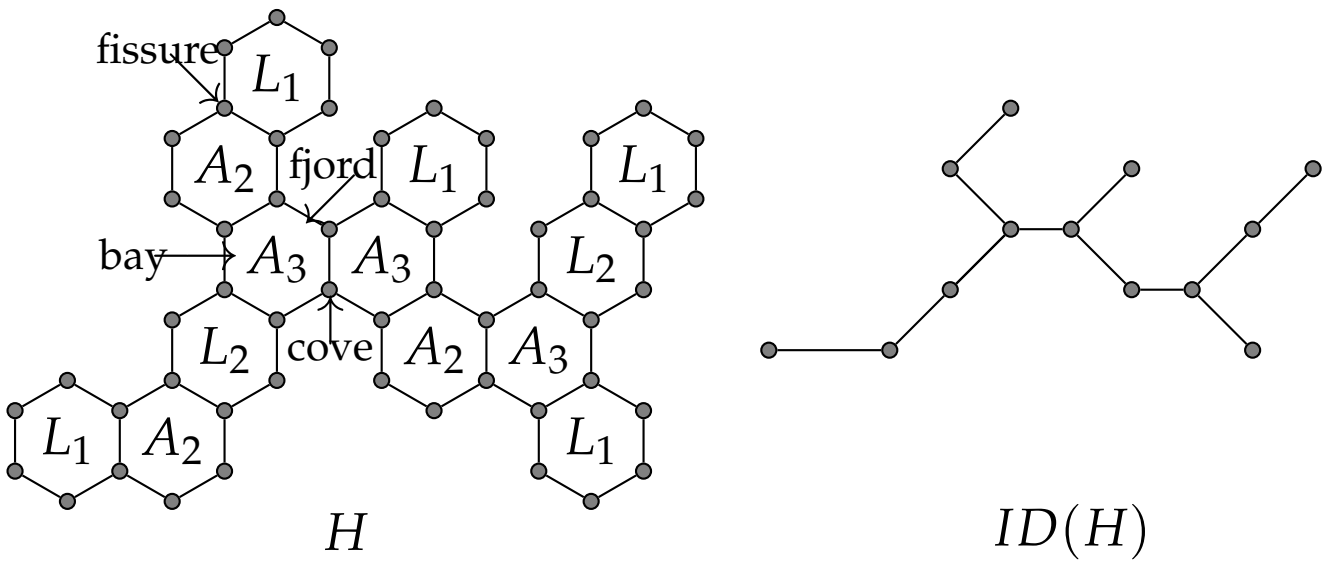

As known from \cite{RRS}, an important subclass of hexagonal systems, which are defined as “hexagonal systems without internal vertices”, is the catacondensed hexagonal systems. There exist four types of hexagons, denoted by $L_1$, $L_2$, $A_2$, and $A_3$\,(see Figure \ref{figure1}). Denote by $l_1$, $l_2$, $a_2$, and $a_3$ for the numbers of $L_1$, $L_2$, $A_2$, and $A_3$-type hexagons in $H$, respectively.


Let $\mathbb{C}(h)$ denote the set of catacondensed hexagonal systems containing $h$ hexagons. For a catacondensed hexagonal system $H$, let $l_1(H)$ and $l_2(H)$ denote the numbers of $L_1$-type and $L_2$-type hexagons in $H$, respectively. For $h\ge 3$, define $\mathbb{C}(h,r)$ as the subset of $\mathbb{C}(h)$ consisting of all systems $H$ satisfying $l_1(H)=r$, where $2\leq r\leq\left\lfloor\frac{h}{2}+1\right\rfloor$.  Furthermore, for each admissible integer $S$, define
$\mathbb{C}(h,r,S)=\left \{ H\in \mathbb{C}(h,r):l_2(h)=S \right \}$.
Since $a_3=l_1-2$ and $h=l_1+l_2+a_2+a_3$ for every catacondensed hexagonal system, it follows that $l_2=h-2r-a_2+2$.
Consequently, the admissible range of $S$ is
$0\leq S\le h-2r+2$ since $a_2\geq 0$.
Hence, the classes $\mathbb{C}(h,r,S)$ form a partition of $\mathbb{C}(h)$, where $2\leq r\leq\left\lfloor\frac{h}{2}+1\right\rfloor$ and $0\leq S\leq h-2r+2$.

Since catacondensed hexagonal systems only contain vertices with degrees $2$ and $3$, all types of their edges can only be expressed as $(2, 2)$, $(2, 3)$, and $(3, 3)$. Thus, for a catacondensed hexagonal system ${H}$, the following holds:
\begin{align}  TI({H})&=f(2,2)\,m_{2,2}+f(2,3)\,m_{2,3}+f(3,3)\,m_{3,3}\nonumber,
\end{align}
where $TI$ is the topological index derived from the symmetric function $f(x,y)$. For a symmetric function $f(x,y)$, we define $\Delta_f:=f(2,2)-2\,f(2,3)+f(3,3)$. {Throughout this section, the extremal
values are ordered by distinct numerical values of
the index, since different structural classes may
attain the same value.}

\begin{Lemma}[\cite{RRS}]\label{lemma3.1}
Let $TI$ be a topological index derived from the function $f(x,y)$ and satisfying{$\Delta_f>0$}. Then, the $i$-th maximal value of $TI$ on $\mathbb{C}(h)$ occurs in the catacondensed hexagonal system corresponding to the $i$-th column of the partition of ${\mathbb{C}(h)}$. Specifically, the following is true:
\begin{enumerate}
\item[\emph{(1)}] {If} 
 $1\leq i\leq \left \lfloor \frac{h}{2}  +1\right \rfloor -2$, {then} the $i$-th maximal value of $TI$ on ${\mathbb{C}(h)} $ occurs in ${\mathbb{C}}(h,\left \lfloor \frac{h}{2} +1 \right \rfloor-i+1,0 )$\emph{;}
\item[\emph{(2)}] {If} $\left \lfloor \frac{h}{2} +1 \right \rfloor-1\le i\le h-3+ \left \lfloor \frac{h}{2} +1 \right \rfloor$, {then} the $i$-th maximal value of $TI$ on ${\mathbb{C}(h)} $ occurs in ${\mathbb{C}}(h,2,i+1-\left \lfloor \frac{h}{2} +1 \right \rfloor )$.
\end{enumerate}

 \end{Lemma}
\begin{Remark}\label{remark1}
If {$\Delta_f<0$}, by replacing the $i$-th maximal value with the $i$-th minimal value, {then} a result dual to the Lemma \ref{lemma3.1} can be obtained.
\end{Remark}
\begin{Lemma}[\cite{RRS}]\label{lemma3.2}
Let $TI$ be a topological index induced by a function $f(x,y)$ such that {$\Delta_f>0$}. Then, the following is true:
\begin{enumerate}
\item[\emph{(1)}]  {If} 
 $U \in {\mathbb{C}}(h,r,S)$ and $V \in {\mathbb{C}}(h,r,S+1)$, then $TI (U) >TI (V)$;

\item[\emph{(2)}]  {If} $U \in {\mathbb{C}}(h,r,S)$ and $V \in{\mathbb{C}}(h,r+1,S+1)$, then $TI (U) = TI (V)$.
\end{enumerate}
\end{Lemma}

To make the organization of the partition explicit, we arrange the classes $\mathbb{C}(h,r,S)$ in a staggered triangular table, where $2\leq r\leq\left\lfloor\frac{h}{2}+1\right\rfloor$ and $0\le S\le h-2$. Each row corresponds to a fixed value of $r$, and $S$ increases from left to right. The row corresponding to $r+1$ is shifted one position to the left relative to the row corresponding to $r$. Equivalently, if we label the columns by the auxiliary index $q = S - r$, then all classes in a fixed column have the same value of $S - r$. The index $q$ is used only to describe the table layout and is not an additional structural {parameter.} 


\begin{adjustwidth}{-\extralength}{0cm}
\begin{center}
\hspace*{4.2cm}
\begin{tikzpicture}[
node distance=1cm and 1cm, 
every node/.style={align=center},
scale=0.7,
]

\draw (-2,1) -- (18.25,1);
\draw (-2,7) -- (18.25,7);
\draw (-2,9) -- (18.25,9);
\draw (0.45,1) -- (0.45,9);
\draw (0.45,7) -- (-2,9);
\draw (-2,1) -- (-2,9);
\draw (18.25,1) -- (18.25,9);

\node (n20) at (10,6) {$(h,2,0)$};
\node (n21) at (12,6) {$(h,2,1)$};
\node (n2dots) at (14,6) {$\dots$};
\node (n2h) at (16,6) {$(h,2,h-2)$};

\node (n30) at (8,5) {$(h,3,0)$};
\node (n31) at (10,5) {$(h,3,1)$};
\node (n32) at (12,5) {$(h,3,2)$};
\node (n3dots) at (14,5) {$\dots$};

\node (n40) at (6,4) {$(h,4,0)$};
\node (n41) at (8,4) {$(h,4,1)$};
\node (n42) at (10,4) {$(h,4,2)$};
\node (n43) at (12,4) {$(h,4,3)$};
\node (n4dots) at (14,4) {$\dots$};

\node (n50) at (-1,7.5) {\scalebox{0.75}{$Row(r)$}};
\node (n51) at (-0.5,8.8) {\scalebox{0.75}{$column$}};
\node (n52) at (-0.5,8.5) {\scalebox{0.6}{$(q = S-r)$}};
\node (n53) at (-1,6) {$r=2$};
\node (n54) at (-1,5) {$r=3$};
\node (n55) at (-1,4) {$r=4$};
\node (n56) at (-1,3.25) {$\vdots$};
\node (n57) at (-0.8,2) {\scalebox{0.75}{$r=\left\lfloor \frac{h}{2}+1\right\rfloor$}};

\node (n50) at (5.8,8) {$-4$};
\node (n51) at (7.8,8) {$-3$};
\node (n52) at (9.8,8) {$-2$};
\node (n53) at (11.8,8) {$-1$};
\node (n54) at (14,8) {$\dots$};
\node (n55) at (16,8) {$h-4$};
\node (n56) at (4,8) {$\dots$};
\node (n57) at (2,8) {$-\left\lfloor \frac{h}{2}+1\right\rfloor$};

\node (vdots) at (4,3) [rotate=135] {$\vdots$};

\node (nlast0) at (2,2) {\scalebox{0.75}{$\left(h,\left\lfloor \frac{h}{2}+1\right\rfloor,0\right)$}};
\node (nlastdots) at (4,2) {$\dots$};
\end{tikzpicture}    
\end{center}
\end{adjustwidth}
\noindent

Thus, two consecutive classes in the same column have the form $\mathbb{C}(h,r,S)$ and 
$\mathbb{C}(h,r+1,S+1)$,
whenever both classes are admissible. By Lemma \ref{lemma3.2}\,(1), $TI$ strictly decreases from left to right along each row. By Lemma \ref{lemma3.2}\,(2), $TI$ remains constant within each column. Therefore, for $\Delta_f>0$, the topological
index $TI$ is constant on each column of the partition and strictly decreases from left to right in each
row.

\begin{Corollary}\label{corollary3.3}
Let $TI$ be a topological index induced by a function $f(x,y)$ such that {$\Delta_f<0$}. Then
\noindent\emph{(1)}  If $U \in {\mathbb{C}}(h,r,S)$ and $V \in {\mathbb{C}}(h,r,S+1)$ then $TI (U)<TI (V)$;

\noindent\emph{(2)}  If $U \in {\mathbb{C}}(h,r,S)$ and $V \in {\mathbb{C}}(h,r+1,S+1)$ then $TI(U)=TI(V)$.   
\end{Corollary}

Since {$\Delta_f<0$}, it follows that $TI$ is constant on each column of the partition and strictly increases from
left to right in each row.

\begin{Lemma}[\cite{RRS}]\label{lemma3.4}
{If $H\in\mathbb{C}(h)$}, 
then
\begin{align}
TI(H)=&~[f(2,2)+2\,f(2,3)+2f(3,3)]\,h+[f(2,2)-2\,f(2,3)+f(3,3)]\,(l_1-l_2)\nonumber\\[2mm]
&+[2\,f(2,2)+4\,f(2,3)-5\,f(3,3)].\nonumber
\end{align}
\end{Lemma}

{By using the result in}  Lemma \ref{lemma3.4}, {if $H,\,H^\prime\in\mathbb{C}(h)$}, then
\begin{align}
TI(H)-TI({H^\prime})=[f(2,2)-2\,f(2,3)+f(3,3)][l_1(H)-l_1({H^\prime})+l_2({H^\prime})-l_2(H)].\nonumber
\end{align}
Therefore, the order relation among catacondensed hexagonal systems with a fixed number of hexagons strongly depends on $\Delta_f$. Motivated by the function
$f(x,y)=\big(x^\alpha+y^\alpha+x^{\frac{\alpha}{2}}y^{\frac{\alpha}{2}}\big)^\beta$,
we introduce the generalized Euler Sombor index $EU_{\alpha,\beta}$. Its formal definition is given as follows
\begin{align}
EU_{\alpha,\beta}(G)=\sum_{uv\in E(G)}\left(d_u^{\alpha}+d_v^{\alpha}+d_u^{\frac{\alpha}{2}}d_v^{\frac{\alpha}{2}}\right)^\beta.\nonumber
\end{align}
\begin{Lemma}\label{lemma3.5}
Assume that $a>0$ {and $a\neq 1$}. Let  
\begin{align}
{\varphi}(t)=1+t^{\ln_{}{a}}-2\,t^{\ln_{}{\frac{a+\sqrt{a}+1}{3}}},~~ t\in {(0,+\infty)}, \nonumber
\end{align}
then ${\varphi}(t)=0$ has a unique root at  $t_0=t_0(a)$ in $(1,+\infty)$. Moreover, ${\varphi}(t)> 0$ for $t\in (0,1)\cup (t_0,+\infty )$, ${\varphi}(t)<0$ for $t\in (1,t_0)$.
\end{Lemma}

\begin{proof} 
Put
\begin{align}
    b=\frac{a+\sqrt{a}+1}{3}, \, A=lna, \, B=lnb.\nonumber
\end{align}

Since
\begin{align}
    b-\sqrt{a}=\frac{(\sqrt{a}-1 )^2}{3} > 0,\nonumber
\end{align}
it follows that $b>\sqrt{a}$, and hence $2B > A$. Furthermore, if $a > 1$, then $A > B > 0$; if $0 < a < 1$, then $A < B < 0$.

Differentiating ${\varphi}(t)=1+t^A-2\,t^B$, we obtain
\begin{align}
{\varphi}'(t)&=At^{A-1}-2Bt^{B-1}=t^{B-1}(At^{A-B}-2B) .\nonumber
\end{align}   
Consequently, ${\varphi}'(t) = 0$ if and only if
\begin{align}
t^{A-B}=\frac{2B}{A}~~\Longrightarrow~~t=t_1:=\left (  \frac{2B}{A}\right )^{\frac{1}{A-B} } .\nonumber
\end{align}
We consider the following two cases.

\vspace{2mm}

\noindent
${\bf Case\,1.}$ $a > 1$. In this case, $A > B > 0$. Since $2B > A$, we have $\frac{2B}{A} > 1$ and $A - B > 0$. It follows that
$t_1 > 1$. Moreover, the function $A t^{A-B} - 2B$ is strictly increasing, because $A(A - B) > 0$. Hence
\begin{align}
\varphi'(t)< 0 \quad (0 < t < t_1),\quad   
\varphi'(t)> 0 \quad (t>t_1).\nonumber
\end{align}
Also,
\begin{align}
\lim\limits_{t\to 0^+}\,{\varphi}(t)=1,\quad \lim\limits_{t \to +\infty} {\varphi}(t)=+\infty.\nonumber
\end{align}
\noindent
${\bf Case\,2.}$ $0 < a < 1$. In this case, $A < B < 0$. Since $2B > A$, we have $0 < \frac{2B}{A} < 1$ and $A - B < 0$. Thus, again $t_1 > 1$. Furthermore, $A(A - B) > 0$, so $A t^{A-B} - 2B$ is strictly increasing. Therefore,
\begin{align}
\varphi'(t)< 0 \quad (0 < t < t_1), \quad  
\varphi'(t)> 0 \quad (t>t_1).\nonumber
\end{align}
In this case, the limits are
\begin{align}
\lim\limits_{t\to 0^+}\,{\varphi}(t)=+\infty,\quad \lim\limits_{t \to +\infty} {\varphi}(t)=1.\nonumber
\end{align}

In both cases,
\begin{align}
 \varphi(1) = 0,\quad \varphi'(1) = A - 2B < 0. \nonumber  
\end{align}
Since $t_1 > 1$, it follows that the function $\varphi$ is strictly decreasing on $(0,t_1)$ and strictly increasing on $(t_1,+\infty)$. Consequently, $\varphi(t) > 0$ for $0 < t < 1$, and $\varphi(t) < 0$ for $1 < t \le t_1$. In addition, the above limits show that $\varphi(t)$ eventually becomes positive as $t \to +\infty$. Since $\varphi$ is strictly increasing on $(t_1,+\infty)$, there exists a unique $t_0 > t_1 > 1$ such that $\varphi(t_0) = 0$. Therefore,
\begin{align}
\varphi(t)
\begin{cases}
> 0 ~~~~  \text{ for } t\in (0,1)\cup (t_0,+\infty) \nonumber\\[1mm]
< 0 ~~~~  \text{ for } t\in (1,t_0)
\end{cases}
\nonumber
\end{align}
This completes the proof.
\end{proof}

For each $\alpha\in\mathbb R\setminus\{0\}$, set $a=(\frac{2}{3})^\alpha$, and define $
\beta_0(\alpha)=\ln t_0\!\left(\left(\frac23\right)^\alpha\right),$
where $t_0(a)>1$ is the unique solution of
\begin{align}
 1 + t^{ln a} - 2\,t^{ln_{}{\frac{a+\sqrt{a}+1}{3}}}=0.\nonumber 
\end{align}
Equivalently, $\beta_0(\alpha)$ is the unique positive solution of
\begin{align}
 1 + \left(\frac23\right)^{\alpha \beta_0}
- 2\left[
\frac{\left(\frac23\right)^\alpha
+\left(\frac23\right)^{\frac{\alpha }{2} }+1}{3}
\right]^{\beta_0}
=0.\nonumber   
\end{align}
In particular, $\beta_0(\alpha)>0$ for every $\alpha\neq 0$.

\vspace{2mm}

Let $EU_{\alpha,\beta}(i)$ denote the $i$-th maximal value and $EU_{\alpha,\beta,i}$ denote the  $i$-th minimal value of $EU_{\alpha,\beta}$, respectively.
{Here, successive extremal values refer
to distinct values of the index, since different
structural classes may attain the same value.}
\begin{Theorem}\label{theorem3.6}
Let $\alpha,\beta\in \mathbb{R}\setminus\{0\}$, and let 
$\beta_0=\beta_0(\alpha)=\ln t_0\!\left(\left(\frac23\right)^\alpha\right),$
where $t_0=t_0(a)$ is the constant in Lemma  \emph{\ref{lemma3.5} and $a=\left(
\frac{2}{3}\right)^{\alpha}$, $t=e^\beta$. Then, for any $H\in\mathbb{C}(h)$}, the following is true:
\begin{enumerate}
\item[\emph{(1)}] {Let} 
 $\beta\in (-\infty,0)\cup (\beta _0,+\infty)$. 
{If} $1\leq i\leq\left\lfloor\frac{h}{2} +1\right\rfloor-2$, then $EU_{\alpha,\beta}(i)$ is attained when ${H\in\mathbb{C}}(h,\left \lfloor\frac{h}{2}+1 \right\rfloor-i+1,0)$. {If} $\left\lfloor \frac{h}{2} +1 \right \rfloor-1\le i\le h-3+ \left \lfloor \frac{h}{2} +1 \right \rfloor$, {then $EU_{\alpha,\beta}(i)$} is attained when  ${H\in\mathbb{C}}(h,2,i+1-\left \lfloor \frac{h}{2} +1 \right \rfloor )$.
\item[\emph{(2)}] {Let} $\beta\in(0,\beta _0)$. If $1\leq i\leq \left\lfloor\frac{h}{2}+1\right\rfloor -2$, {then $EU_{\alpha,\beta,i}$} is attained when ${H\in\mathbb{C}}(h,\left\lfloor\frac{h}{2}+1\right\rfloor-i+1,0)$, and if $\left\lfloor\frac{h}{2} +1 \right \rfloor-1\leq i\leq h-3+\left\lfloor \frac{h}{2}+1\right\rfloor$, {then $EU_{\alpha,\beta,i}$} is attained when ${H\in \mathbb{C}}(h,2,i+1-\left\lfloor\frac{h}{2}+1 \right \rfloor )$.
\item[\emph{(3)}] {If} $\beta=\beta_0$, then all catacondensed hexagonal systems in $\mathbb{C}(h)$ have the same Euler Sombor index. More precisely,
$EU_{\alpha,\beta_0}(H)=EU_{\alpha,\beta_0}(H')$ for all $H,H'\in \mathbb{C}(h)$.
\end{enumerate}

\end{Theorem}
\begin{proof}
Now define a function $f(x,y)=(x^{\alpha}+y^{\alpha}+x^{\frac{\alpha}{2}}y^{\frac{\alpha }{2}})^{^{\beta}}$, where $x,y\in (0,+\infty )$. Substituting the function $f(x,y)$ into {$\Delta_f$}, we have
{\small\begin{align}
\Delta_f&=f(2,2)-2\,f(2,3)+f(3,3) \nonumber\\[2mm]
&=\big(2^{\alpha } +2^{\alpha }+2^{\frac{\alpha }{2} }2^{\frac{\alpha }{2} } \big)^{\beta } 
-2\,\big(2^{\alpha } +3^{\alpha }+2^{\frac{\alpha }{2} }3^{\frac{\alpha }{2} } \big)^{\beta }
+\big(3^{\alpha } +3^{\alpha }+3^{\frac{\alpha }{2} }3^{\frac{\alpha }{2} } \big)^{\beta } \nonumber\\[2mm]
&=3^{\beta }2^{\alpha \beta } 
-2\,\big(2^{\alpha } +3^{\alpha }+2^{\frac{\alpha }{2} }3^{\frac{\alpha}{2}}\big)^{\beta}
+ 3^{\beta }3^{\alpha \beta }\nonumber\\[2mm]
&=3^{\alpha\beta+\beta}\left[1+\left(\frac{2}{3}\right)^{\alpha\beta}
-2\left(\frac{2^{\alpha }+3^{\alpha}+2^{\frac{\alpha}{2}}3^{\frac{\alpha }{2}}}{3^{\alpha+1}}\right)^{\beta}\right] \nonumber\\[2mm]
&=3^{\alpha\beta+\beta}\left\{1+\left(\frac{2}{3}\right)^{\alpha \beta }
-2\left[\frac{1}{3}\left(\left(\frac{2}{3} \right)^{\alpha } +1+\left(\frac{2}{3}\right )^{\frac{\alpha }{2} }\right )\right]^{\beta }\right\}\nonumber
\end{align}
\begin{align}
&=3^{\alpha\beta+\beta}\left\{1+a^{\beta }
-2\left [ \frac{1}{3}\left(a+\sqrt{a} +1\right)\right ] ^{\beta }\right\}\nonumber\\[2mm]
&=3^{\alpha\beta+\beta}\left(1+t^{\ln a} 
-2\,t^{\ln \frac{a+\sqrt{a}+1 }{3} } \right)
=3^{\alpha\beta+\beta}\,{\varphi}(t),\nonumber 
\end{align}}
where $\varphi$ is the auxiliary function in Lemma \ref{lemma3.5} with $a=(\frac{2}{3})^\alpha$. Since $3^{\alpha\beta+\beta}>0$, the sign of $\Delta_f$ is the same as the sign of $\varphi(t)$.

\begin{enumerate}
\item[(1)] {If} 
 $\beta\in (-\infty, 0) \cup (\beta_0, +\infty)$,  {then $\Delta_f>0$}. According to Lemma \ref{lemma3.1}, {if} $1\leq i\leq \left \lfloor \frac{h}{2}+1\right\rfloor-2$, then $EU_{\alpha,\beta}(i)$  is attained in ${\mathbb{C}(h)}$ when ${H\in\mathbb{C}}(h,\left\lfloor\frac{h}{2}+1\right\rfloor-i+1,0)$, {and if} $\left\lfloor\frac{h}{2}+1 \right\rfloor-1\leq i\leq h-3+\left\lfloor \frac{h}{2}+1\right\rfloor$, {then $EU_{\alpha,\beta}(i)$} is attained {when} ${H\in\mathbb{C}}(h,2,i+1-\left \lfloor \frac{h}{2} +1 \right \rfloor )$. 

 
\item[(2)] {When} $\beta\in (0, \beta_0)$, {$\Delta_f<0$}. According to Remark \ref{remark1}, if $1\leq i\leq\left\lfloor\frac{h}{2}+1\right\rfloor-2$, the $EU_{\alpha,\beta,i}$ is attained in ${\mathbb{C}(h)}$ when $H\in {\mathbb{C}}(h,\left\lfloor\frac{h}{2}+1\right\rfloor-i+1,0)$; if $\left\lfloor\frac{h}{2}+1\right\rfloor-1\leq i\leq h-3+\left\lfloor\frac{h}{2}+1\right \rfloor$, the $EU_{\alpha,\beta,i}$ is attained in ${\mathbb{C}(h)}$ when $H\in \mathbb{C}(h,2,i+1-\left \lfloor \frac{h}{2} +1 \right \rfloor )$. 

\item[(3)] {If} $\beta=\beta_0$, then $e^\beta = t_0$. By Lemma \ref{lemma3.5}, $\varphi(t_0)=0$, and hence $\Delta f = 0$. Therefore, by Lemma \ref{lemma3.4}, for any $H,H'\in \mathbb{C}(h)$,
\begin{align}
EU_{\alpha,\beta_0}(H)-EU_{\alpha,\beta_0}(H')=\Delta_ f\big[l_1(H)-l_1(H')+l_2(H')-l_2(H)\big]
=0.\nonumber    
\end{align} 
Consequently, all catacondensed hexagonal systems with the same number $h$ of hexagons have the same Euler Sombor index.
\end{enumerate}
\end{proof}

{According to the proof of Theorem \ref{theorem3.6}, one can get the following remark.}

\begin{Remark}
{By using Lemma \emph{\ref{lemma3.2}} and Corollary \emph{\ref{corollary3.3}} on $H\in\mathbb{C}(h)$,}  

\begin{enumerate}
\item[\emph{(1)}] {{If} 
 $\beta\in (-\infty,0)\cup(\beta_0,+\infty)$, then $$EU_{\alpha,\beta}(i)\in \left[EU_{\alpha,\beta}\left(\mathbb{C}(h,2,h-2)\right),EU_{\alpha,\beta}\left(\mathbb{C}\left(h,\left\lfloor\frac{h}{2}+1 \right\rfloor,0\right)\right)\right].$$}

\item[\emph{(2)}] {If} $\beta\in (0,\beta_0)$, then $$EU_{\alpha,\beta,i}\in \left[EU_{\alpha,\beta}\left(\mathbb{C}(h,\left\lfloor\frac{h}{2}+1 \right\rfloor,0)\right),EU_{\alpha,\beta}\left(\mathbb{C}(h,2,h-2)\right)\right].$$

\item[\emph{(3)}] {If} $\beta=\beta_0$, then all values of $EU_{\alpha,\beta}$ on $\mathbb{C}(h)$ coincide. In particular, the minimum and maximum values are equal, and the interval between them degenerates to a single point.
\end{enumerate}
\end{Remark}

According to \cite{LYHT}, 
the \emph{inner dual graph} of a catacondensed hexagonal system $H$ is denoted by $ID(H)$, {see Figure \ref{figure1}}. If the inner dual graph $ID(H)$ is a tree with $h$ vertices, then $H$ happens to be the catacondensed hexagonal system with $h$ hexagons, and the set of such systems is denoted by $\mathcal{CH}\mathcal{S}_h$. If the inner dual graph $ID(H)$ is a path with
$h$ vertices, then $H$ is called a hexagonal
chain with $h$ hexagons. A linear hexagonal chain with
$h$ hexagons, denoted by $L_h$, is a hexagonal
chain in which all hexagons are arranged in
a straight line. Along the perimeter of a catacondensed hexagonal system, a path with degree sequence $(2,3,2)$ is called a \emph{fissure}, a degree sequence $(2,3,3,2)$ is called a \emph{bay}, a degree sequence $(2,3,3,3, 2)$ is called a \emph{cove}, and a degree sequence $(2,3,3,3,3,2)$ is called a \emph{fjord}. The numbers of fissure, bay, cove, and fjord in a catacondensed hexagonal system $H$ are denoted by $f(H)$, $B(H)$, $C(H)$, and $F(H)$, respectively. An \emph{inlet} of a catacondensed hexagonal system refers to an indentation on the system's perimeter. The number of inlets in $H$ is denoted ${\rho}(H)$. Inlets are classified into four types: fissures, bays, coves, and fjords. Then, ${\rho}(H)=f(H)+B(H)+C(H)+F(H)$.  

\begin{Lemma}[\cite{LYHT}]\label{lemma3.7}
{If} $H\in \mathbb{C}(h)$ {has} $n$ vertices and ${\rho}$ inlets, then $ m_{2,2}=n-2\,h-{\rho}+2$, $ m_{2,3}=2\,{\rho}$ and $ m_{3,3}=3\,h-{\rho}-3$.
\end{Lemma}

Lemma \ref{lemma3.7} yields the
following.
\begin{Lemma}\label{lemma3.8} 
If $H\in\mathbb{C}(h)$ {has} $n$ vertices and ${\rho}$ inlets, then
$EU(H)=2\,\sqrt{3}\,n+5\,\sqrt{3}\,h+(2\,\sqrt{19}-5\,\sqrt{3})\,{\rho}-5\,\sqrt{3}$. 
In particular, if $H\in \mathcal{CH}\mathcal{S}_h$, then $EU(H)=13\,\sqrt{3}\,h+(2\,\sqrt{19}-5\,\sqrt{3}  )\,{\rho}-\sqrt{3}$.
\end{Lemma}

\begin{proof}
If $H\in\mathbb{C}(h)$, then by the definition of $EU$, we have $EU(H)=2\,\sqrt{3}\, m_{2,2}+\sqrt{19}\, m_{2,3}+3\,\sqrt{3}\,m_{3,3}$. Then, by Lemma \ref{lemma3.7}, given that $H$ has $n$ vertices and ${\rho}$ inlets, we have
\begin{align}
 EU(H)=2\,\sqrt{3}\,n+5\,\sqrt{3}\,h+(2\,\sqrt{19}-5\,\sqrt{3})\,{\rho}-5\,\sqrt{3}.\nonumber
\end{align}
Particularly, if $H\in\mathcal{CH}\mathcal{S}_h$, then $H$ has $n=4\,h+2$ vertices. Hence, 
\begin{align}
EU(H)=13\,\sqrt{3}\,h+(2\,\sqrt{19}-5\,\sqrt{3})\,{\rho}-\sqrt{3}.\label{Hu4}
\end{align}
This completes the proof.
\end{proof}

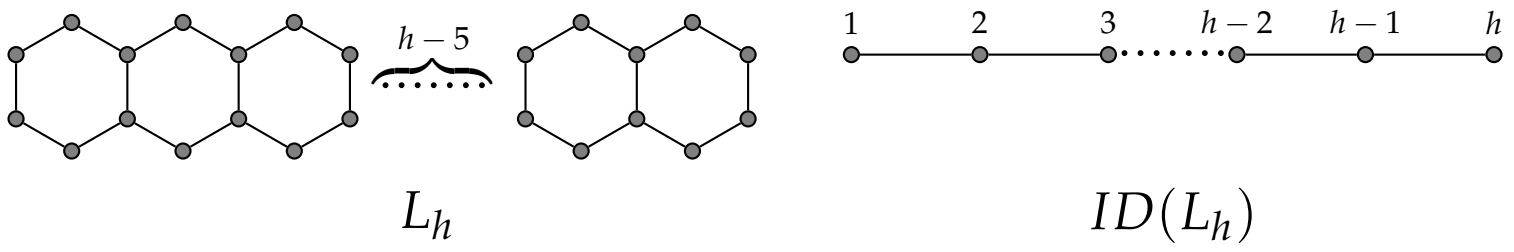
\begin{figure}[H]

\begin{tikzpicture}[scale=0.425, every node/.style={circle, draw, fill=black!50, inner sep=1pt}]
 \node (v) at (-1,0) {};
\node (e0) at (-1,-1) {};
\node (e1) at ({sqrt(3)/2 - 1}, -3/2) {};
\node (e2) at ({sqrt(3) - 1}, -1) {};
\node (e3) at ({sqrt(3) - 1}, 0) {};
\node (e4) at ({sqrt(3)/2 - 1}, 1/2) {};
\node (e5) at ({sqrt(27)/2 - 1}, 1/2) {};
\node (e6) at ({sqrt(12) - 1}, 0) {};
\node (e7) at ({sqrt(12) - 1}, -1) {};
\node (e8) at ({sqrt(27)/2 - 1}, -3/2) {};
\node (e9) at ({sqrt(75)/2 - 1}, 1/2) {};
\node (e10) at ({sqrt(27) - 1}, 0) {};
\node (e11) at ({sqrt(27) - 1}, -1) {};
\node (e12) at ({sqrt(75)/2 - 1}, -3/2) {};
\node (e14) at ({sqrt(48)}, 0) {};
  \node (e15) at ({sqrt(48)}, -1) {};
  \node (e17) at ({sqrt(243)/2},1/2) {};
  \node (e18) at ({sqrt(75)},0) {};
  \node (e19) at ({sqrt(75)},-1) {};
  \node (e20) at ({sqrt(243)/2},-3/2) {};
  \node (e21) at ({sqrt(363)/2},1/2) {};
  \node (e22) at ({sqrt(108)},0) {};
  \node (e23) at ({sqrt(108)},-1) {};
  \node (e24) at ({sqrt(363)/2},-3/2) {};

  \draw (v) -- (e0);
  \draw (e0) -- (e1);
  \draw (e1) -- (e2);
  \draw (e2) -- (e3);
  \draw (e3) -- (e4);
  \draw (e4) -- (v);
  \draw (e3) -- (e5);  
  \draw (e5) -- (e6);
  \draw (e6) -- (e7);
  \draw (e7) -- (e8);
  \draw (e8) -- (e2);
  \draw (e6) -- (e9);  
  \draw (e9) -- (e10);
  \draw (e10) -- (e11);
  \draw (e11) -- (e12);
  \draw (e12) -- (e7); 
  \draw (e14) -- (e15);
  \draw (e14) -- (e17);  
  \draw (e17) -- (e18);
  \draw (e18) -- (e19);
  \draw (e19) -- (e20);
  \draw (e20) -- (e15);
  \draw (e18) -- (e21);
  \draw (e21) -- (e22);
  \draw (e22) -- (e23);
  \draw (e23) -- (e24);
  \draw (e24) -- (e19); 

\node[draw=none, fill=none] at (5.5,-0.5) {$\cdot$}; 
\node[draw=none, fill=none] at (5.25,-0.5) {$\cdot$};
\node[draw=none, fill=none] at (5.75,-0.5) {$\cdot$};
\node[draw=none, fill=none] at (5,-0.5) {$\cdot$};
\node[draw=none, fill=none] at (6,-0.5) {$\cdot$};
\node[draw=none, fill=none] at (4.75,-0.5) {$\cdot$};
\node[draw=none, fill=none] at (6.25,-0.5) {$\cdot$};
\node[draw=none, fill=none] at (5.475,-0.25) {${\small{\overbrace{~~~~~~~~~~}}}$};

\node[draw=none, fill=none] at (5.5,0.25) {\scalebox{0.6}{$h-5$}};
  \node[draw=none, fill=none] at (5.4,-2.5) {$L_h$};     
  \node (u) at (12,0) {};
  \node (t0) at (14,0) {};
  \node (t1) at (16,0) {};
  \node (t2) at (18, 0) {};
  \node (t3) at (20, 0) {};
  \node (t4) at (22, 0) {};

  \draw (u) -- (t0);
  \draw (t0) -- (t1);
  \draw (t2) -- (t3);
  \draw (t3) -- (t4);  

 \node[draw=none, fill=none] at (12,0.5) {\scalebox{0.6}
 {$1$}};
 \node[draw=none, fill=none] at (14,0.5) {\scalebox{0.6}
 {$2$}};
 \node[draw=none, fill=none] at (16,0.5) {\scalebox{0.6}
 {$3$}};
 \node[draw=none, fill=none] at (18,0.5) {\scalebox{0.6}
 {$h-2$}};
 \node[draw=none, fill=none] at (20,0.5) {\scalebox{0.6}
 {$h-1$}};
 \node[draw=none, fill=none] at (22,0.5) {\scalebox{0.6}
 {$h$}}; 
\node[draw=none, fill=none] at (17,0) {$\cdot$}; 
\node[draw=none, fill=none] at (16.75,0) {$\cdot$};
\node[draw=none, fill=none] at (17.25,0) {$\cdot$};
\node[draw=none, fill=none] at (16.5,0) {$\cdot$};
\node[draw=none, fill=none] at (17.5,0) {$\cdot$};
\node[draw=none, fill=none] at (16.25,0) {$\cdot$};
\node[draw=none, fill=none] at (17.75,0) {$\cdot$};
\node[draw=none, fill=none] at (17,-2.5) {$ID(L_h)$};     
\end{tikzpicture}
\caption{Graphs $L_h$ and $ID(L_h)$.}\label{figure2}
\end{figure}

\begin{Lemma}[\cite{LYHT}]\label{lemma3.9}
Let $H\in \mathcal{CH}\mathcal{S}_h$ and {$H$ has ${\rho}$ inlets},
then ${\rho}+3\,a_3+a_2=2\,(h-1)$.
\end{Lemma}
\begin{Lemma}[\cite{LYHT}]\label{lemma3.10}
Let $H\in \mathcal{CH}\mathcal{S}_h$ and {$H$ has ${\rho}$ inlets}, 
then
$a_2+2\,a_3+l_2=h-2$
and
\begin{align*}
{\rho}=\frac{1}{2} \,(h+2+a_2+3\,l_2)\geq 
\left\{\begin{matrix}
\dfrac{h+2}{2}&\mbox{ for } h \mbox{ is even} \\[2mm]
\dfrac{h+3}{2}&\mbox{ for } h \mbox{ is odd}
\end{matrix}\right.
\nonumber
\end{align*}
with the equality holds if and only if either $h$ is even and $a_{2}=l_{2}=0$, or $h$ is odd and $a_2=1$, $l_{2}=0$.
\end{Lemma}
Theorem \ref{theorem3.11} follows
from Lemmas \ref{lemma3.7}--\ref{lemma3.10}.
\begin{Theorem}\label{theorem3.11}
Let $h\ge 3$ and $H\in \mathcal{CH}\mathcal{S}_h$, then
\begin{adjustwidth}{-\extralength}{-2cm}
\begin{align}
(3\,\sqrt{3}+4\,\sqrt{19}  )\,h+9\,\sqrt{3} -4\,\sqrt{19} \geq EU(H)\geq 
\left\{\begin{matrix}
13\,\sqrt{3}\,h+(2\,\sqrt{19}-5\,\sqrt{3})\,\dfrac{h+2}{2} -\sqrt{3}&\mbox{ for } h \text{ is even} \\[1mm]
13\,\sqrt{3}\,h+(2\,\sqrt{19}-5\,\sqrt{3})\,\dfrac{h+3}{2} -\sqrt{3}&\mbox{for } h \text{ is odd}
\end{matrix}\right.\nonumber
\end{align}
\end{adjustwidth}
where left equality holds if and only if $H\cong L_{h}$ ($L_{h}$ denotes 
the linear hexagonal chain in Figure~\ref{figure2}) and right equality holds if and only if either $h$ is even,  $a_{2}=0$ and $a_{3}=\frac{h-2}{2}$ or $h$ is odd, $a_{2}=1$ and $a_{3}=\frac{h-3}{2}$.
\end{Theorem}

\begin{proof}
{
\noindent
{\bf Upper Bound.} If $H\cong L_h$, then $H$ has $5\,h+1$ edges\,(see Figure \ref{figure2}). Hence,  
\begin{align}
EU(H)&=6\,\sqrt{4+4+4}+(h-1)\,\sqrt{9+9+9}+[5\,h+1-(h+5)]\,\sqrt{4+9+6}\nonumber\\[2mm]
&=(3\,\sqrt{3}+4\,\sqrt{19}  )\,h+9\,\sqrt{3} -4\sqrt{19}.\nonumber
\end{align}}
By Lemmas \ref{lemma3.8} and \ref{lemma3.9}, we obtain
\begin{align}
EU(H)&=13\,\sqrt{3}\,h+(2\,\sqrt{19}-5\,\sqrt{3}  )\,{\rho}-\sqrt{3}\nonumber\\[2mm]
&=13\sqrt{3}\,h+(2\sqrt{19}-5\sqrt{3}  )(2\,h-2-3\,a_3-a_2)-\sqrt{3}\nonumber\\[2mm]
&\le 13\,\sqrt{3}\,h+(2\,\sqrt{19}-5\,\sqrt{3}  )(2\,h-2)-\sqrt{3}\nonumber\\[2mm]
&=(3\,\sqrt{3}+4\,\sqrt{19}  )\,h+9\,\sqrt{3} -4\,\sqrt{19}={EU(L_h)}, \nonumber
\end{align}
where the equality holds if and only if $3\,a_3+a_2=0$, that is, $a_2=a_3=0$, that is, $H\cong L_h$.

\vspace{2mm}

\noindent
{\bf Lower Bound.}
By Lemma \ref{lemma3.10} with (\ref{Hu4}), we obtain
\begin{adjustwidth}{-\extralength}{-2cm}
\begin{align}
EU(H)=13\,\sqrt{3}\,h+(2\,\sqrt{19}-5\,\sqrt{3})\,{\rho}-\sqrt{3}\geq 
\begin{cases}
  13\,\sqrt{3}\,h+(2\,\sqrt{19}-5\,\sqrt{3}  )\,\dfrac{h+2}{2} -\sqrt{3} &\mbox{ for } h \mbox{ is even} \\[1mm]
  13\,\sqrt{3}\,h+(2\,\sqrt{19}-5\,\sqrt{3}  )\,\dfrac{h+3}{2} -\sqrt{3}&\mbox{ for } h \mbox{ is odd.}
\end{cases}\nonumber
\end{align}
\end{adjustwidth}
By Lemma \ref{lemma3.10}, we have $a_2+2
\,a_3+l_2=h-2$. Hence, if $h$ is even, then $a_{2}=l_{2}=0$ and $a_3=\frac{h-2}{2}$ and if $h$ is odd, then $l_{2}=0$, $a_{2}=1$ and $a_3=\frac{h-3}{2}$.
\end{proof}

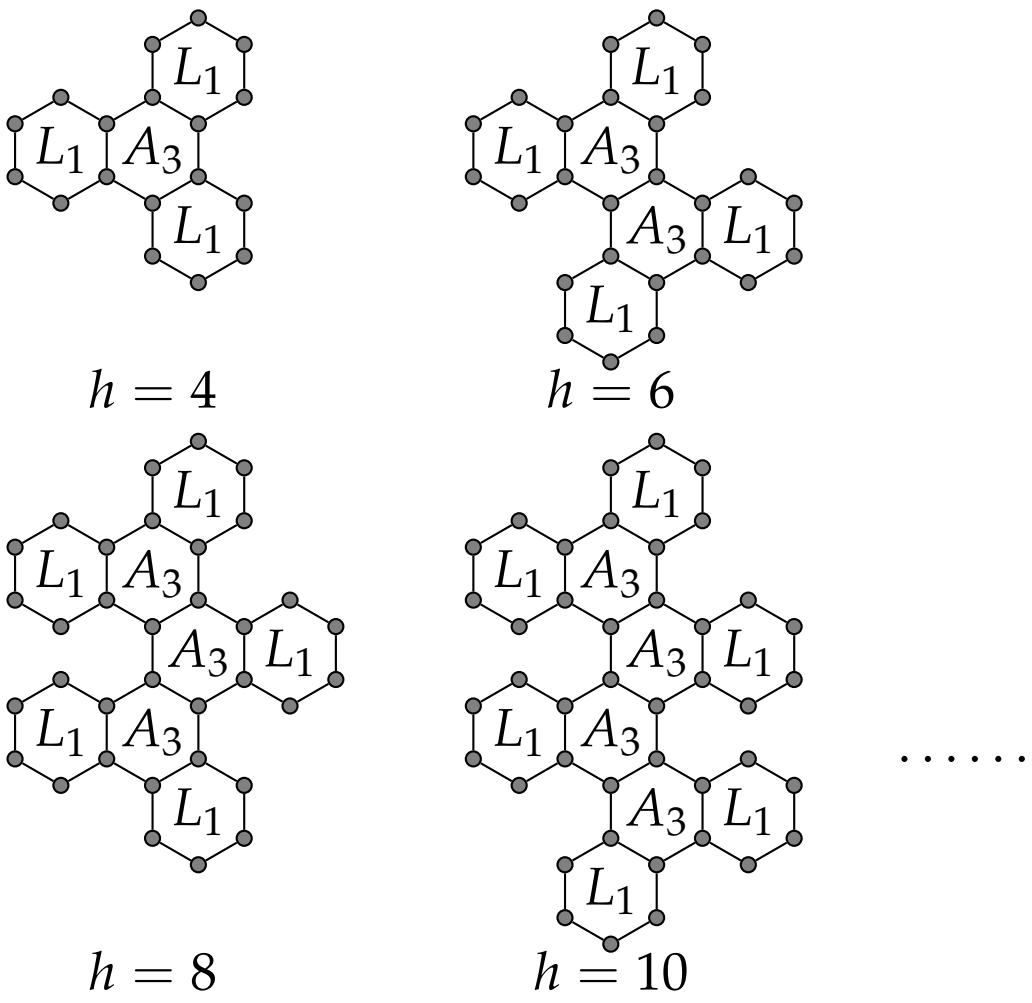
\begin{figure}[H]

\begin{tikzpicture}[scale=0.35, every node/.style={circle, draw, fill=black!50, inner sep=1pt}]
  \node (v) at (0,0) {};
  \node (e0) at (0,-1) {};
  \node (e1) at ({sqrt(3)/2}, -3/2) {};
  \node (e2) at ({sqrt(3)}, -1) {};
  \node (e3) at ({sqrt(3)}, 0) {};
  \node (e4) at ({sqrt(3)/2}, 1/2) {};
  \node (e5) at ({sqrt(27)/2}, 1/2) {};
  \node (e6) at ({sqrt(12)}, 0) {};
  \node (e7) at ({sqrt(12)}, -1) {};
  \node (e8) at ({sqrt(27)/2}, -3/2) {};
  \node (e9) at ({sqrt(27)/2}, -5/2) {};
  \node (e10) at ({sqrt(12)}, -3) {};
  \node (e11) at ({sqrt(75)/2}, -5/2) {};
  \node (e12) at ({sqrt(75)/2}, -3/2) {}; 
  \node (e13) at ({sqrt(27)/2}, 3/2) {};
  \node (e14) at ({sqrt(12)}, 2) {};
  \node (e15) at ({sqrt(75)/2}, 3/2) {};
  \node (e16) at ({sqrt(75)/2}, 1/2) {};

  \draw (v) -- (e0);
  \draw (e0) -- (e1);
  \draw (e1) -- (e2);
  \draw (e2) -- (e3);
  \draw (e3) -- (e4);
  \draw (e4) -- (v);
  \draw (e3) -- (e5);  
  \draw (e5) -- (e6);
  \draw (e6) -- (e7);
  \draw (e7) -- (e8);
  \draw (e8) -- (e2);
  \draw (e8) -- (e9);  
  \draw (e9) -- (e10);
  \draw (e10) -- (e11);
  \draw (e11) -- (e12);
  \draw (e12) -- (e7);
  \draw (e5) -- (e13); 
  \draw (e13) -- (e14);  
  \draw (e14) -- (e15);
  \draw (e15) -- (e16);
  \draw (e16) -- (e6);  

  \node[draw=none, fill=none] at ({sqrt(3)/2},-0.5) {$L_1$};
  \node[draw=none, fill=none] at ({sqrt(12)},1) {$L_1$}; 
  \node[draw=none, fill=none] at ({sqrt(12)},-2) {$L_1$};       
  \node[draw=none, fill=none] at ({sqrt(27)/2},-0.5) {$A_3$};
  \node[draw=none, fill=none] at ({sqrt(27)/2},-5) {$h=4$}; 

  \node (u) at ({sqrt(75)},0) {};
  \node (f0) at ({sqrt(75)},-1) {};
  \node (f1) at ({sqrt(363)/2}, -3/2) {};
  \node (f2) at ({sqrt(108)}, -1) {};
  \node (f3) at ({sqrt(108)}, 0) {};
  \node (f4) at ({sqrt(363)/2}, 1/2) {};
  \node (f5) at ({sqrt(507)/2}, 1/2) {};
  \node (f6) at ({sqrt(147)}, 0) {};
  \node (f7) at ({sqrt(147)}, -1) {};
  \node (f8) at ({sqrt(507)/2}, -3/2) {};
  \node (f9) at ({sqrt(507)/2}, -5/2) {};
  \node (f10) at ({sqrt(147)}, -3) {};
  \node (f11) at ({sqrt(675)/2}, -5/2) {};
  \node (f12) at ({sqrt(675)/2}, -3/2) {}; 
  \node (f13) at ({sqrt(507)/2}, 3/2) {};
  \node (f14) at ({sqrt(147)}, 2) {};
  \node (f15) at ({sqrt(675)/2}, 3/2) {};
  \node (f16) at ({sqrt(675)/2}, 1/2) {};
  \node (f17) at ({sqrt(108)}, -3) {};
  \node (f18) at ({sqrt(108)}, -4) {};
  \node (f19) at ({sqrt(507)/2}, -9/2) {};
  \node (f20) at ({sqrt(147)}, -4) {}; 
  \node (f21) at ({sqrt(192)}, -1) {};
  \node (f22) at ({sqrt(867)/2}, -3/2) {};
  \node (f23) at ({sqrt(867)/2}, -5/2) {};
  \node (f24) at ({sqrt(192)}, -3) {};

  \draw (u) -- (f0);
  \draw (f0) -- (f1);
  \draw (f1) -- (f2);
  \draw (f2) -- (f3);
  \draw (f3) -- (f4);
  \draw (f4) -- (u);
  \draw (f3) -- (f5);  
  \draw (f5) -- (f6);
  \draw (f6) -- (f7);
  \draw (f7) -- (f8);
  \draw (f8) -- (f2);
  \draw (f8) -- (f9);  
  \draw (f9) -- (f10);
  \draw (f10) -- (f11);
  \draw (f11) -- (f12);
  \draw (f12) -- (f7);
  \draw (f5) -- (f13); 
  \draw (f13) -- (f14);  
  \draw (f14) -- (f15);
  \draw (f15) -- (f16);
  \draw (f16) -- (f6);
  \draw (f9) -- (f17);
  \draw (f17) -- (f18);
  \draw (f18) -- (f19);
  \draw (f19) -- (f20); 
  \draw (f20) -- (f10);  
  \draw (f12) -- (f21);
  \draw (f21) -- (f22);
  \draw (f22) -- (f23);
  \draw (f23) -- (f24);
  \draw (f24) -- (f11); 

  \node[draw=none, fill=none] at ({sqrt(363)/2},-0.5) {$L_1$};
  \node[draw=none, fill=none] at ({sqrt(147)},1) {$L_1$}; 
  \node[draw=none, fill=none] at ({sqrt(507)/2},-3.5) {$L_1$};
  \node[draw=none, fill=none] at ({sqrt(192)},-2) {$L_1$};   
  \node[draw=none, fill=none] at ({sqrt(147)},-2) {$A_3$};       
  \node[draw=none, fill=none] at ({sqrt(507)/2},-0.5) {$A_3$};
  \node[draw=none, fill=none] at ({sqrt(507)/2},-5) {$h=6$}; 

  \node (w) at (0,-8) {};
  \node (g0) at (0,-9) {};
  \node (g1) at ({sqrt(3)/2}, -19/2) {};
  \node (g2) at ({sqrt(3)}, -9) {};
  \node (g3) at ({sqrt(3)}, -8) {};
  \node (g4) at ({sqrt(3)/2}, -15/2) {};
  \node (g5) at ({sqrt(27)/2}, -15/2) {};
  \node (g6) at ({sqrt(12)}, -8) {};
  \node (g7) at ({sqrt(12)}, -9) {};
  \node (g8) at ({sqrt(27)/2}, -19/2) {};
  \node (g9) at ({sqrt(27)/2}, -21/2) {};
  \node (g10) at ({sqrt(12)}, -11) {};
  \node (g11) at ({sqrt(75)/2}, -21/2) {};
  \node (g12) at ({sqrt(75)/2}, -19/2) {}; 
  \node (g13) at ({sqrt(27)/2}, -13/2) {};
  \node (g14) at ({sqrt(12)}, -6) {};
  \node (g15) at ({sqrt(75)/2}, -13/2) {};
  \node (g16) at ({sqrt(75)/2}, -15/2) {};
  \node (g17) at ({sqrt(27)}, -9) {};
  \node (g18) at ({sqrt(147)/2}, -19/2) {}; 
  \node (g19) at ({sqrt(147)/2}, -21/2) {};
  \node (g20) at ({sqrt(27)}, -11) {}; 
  \node (g21) at ({sqrt(3)}, -11) {};
  \node (g22) at ({sqrt(3)}, -12) {};  
  \node (g23) at ({sqrt(12)}, -12) {};
  \node (g24) at ({sqrt(27)/2}, -25/2) {}; 
  \node (g25) at ({sqrt(3)/2}, -21/2) {};
  \node (g26) at (0, -11) {};
  \node (g27) at (0, -12) {};
  \node (g28) at ({sqrt(3)/2}, -25/2) {};
  \node (g29) at ({sqrt(27)/2}, -27/2) {};
  \node (g30) at ({sqrt(12)}, -14) {}; 
  \node (g31) at ({sqrt(75)/2}, -27/2) {};
  \node (g32) at ({sqrt(75)/2}, -25/2) {};
  
  \draw (w) -- (g0);
  \draw (g0) -- (g1);
  \draw (g1) -- (g2);
  \draw (g2) -- (g3);
  \draw (g3) -- (g4);
  \draw (g4) -- (w);
  \draw (g3) -- (g5);  
  \draw (g5) -- (g6);
  \draw (g6) -- (g7);
  \draw (g7) -- (g8);
  \draw (g8) -- (g2);
  \draw (g8) -- (g9);  
  \draw (g9) -- (g10);
  \draw (g10) -- (g11);
  \draw (g11) -- (g12);
  \draw (g12) -- (g7);
  \draw (g5) -- (g13); 
  \draw (g13) -- (g14);  
  \draw (g14) -- (g15);
  \draw (g15) -- (g16);
  \draw (g16) -- (g6);  
  \draw (g12) -- (g17);  
  \draw (g17) -- (g18);
  \draw (g18) -- (g19);
  \draw (g19) -- (g20);
  \draw (g20) -- (g11);  
  \draw (g9) -- (g21);
  \draw (g21) -- (g22);
  \draw (g22) -- (g24);
  \draw (g23) -- (g24);  
  \draw (g23) -- (g10);
  \draw (g21) -- (g25);
  \draw (g25) -- (g26);
  \draw (g26) -- (g27);  
  \draw (g27) -- (g28);
  \draw (g28) -- (g22);  
  \draw (g24) -- (g29);
  \draw (g29) -- (g30);
  \draw (g30) -- (g31);  
  \draw (g31) -- (g32);
  \draw (g32) -- (g23);  

  \node[draw=none, fill=none] at ({sqrt(3)/2},-8.5) {$L_1$};
  \node[draw=none, fill=none] at ({sqrt(12)},-7) {$L_1$};
  \node[draw=none, fill=none] at ({sqrt(3)/2},-11.5) {$L_1$}; 
  \node[draw=none, fill=none] at ({sqrt(12)},-13) {$L_1$};   
  \node[draw=none, fill=none] at ({sqrt(27)},-10) {$L_1$};         
  \node[draw=none, fill=none] at ({sqrt(12)},-10) {$A_3$};       
  \node[draw=none, fill=none] at ({sqrt(27)/2},-8.5) {$A_3$};
  \node[draw=none, fill=none] at ({sqrt(27)/2},-11.5) {$A_3$};  
  \node[draw=none, fill=none] at ({sqrt(27)/2},-16) {$h=8$}; 

  \node (z) at ({sqrt(75)},-8) {};
  \node (h0) at ({sqrt(75)},-9) {};
  \node (h1) at ({sqrt(363)/2}, -19/2) {};
  \node (h2) at ({sqrt(108)}, -9) {};
  \node (h3) at ({sqrt(108)}, -8) {};
  \node (h4) at ({sqrt(363)/2}, -15/2) {};
  \node (h5) at ({sqrt(507)/2}, -15/2) {};
  \node (h6) at ({sqrt(147)}, -8) {};
  \node (h7) at ({sqrt(147)}, -9) {};
  \node (h8) at ({sqrt(507)/2}, -19/2) {};
  \node (h9) at ({sqrt(507)/2}, -21/2) {};
  \node (h10) at ({sqrt(147)}, -11) {};
  \node (h11) at ({sqrt(675)/2}, -21/2) {};
  \node (h12) at ({sqrt(675)/2}, -19/2) {}; 
  \node (h13) at ({sqrt(507)/2}, -13/2) {};
  \node (h14) at ({sqrt(147)}, -6) {};
  \node (h15) at ({sqrt(675)/2}, -13/2) {};
  \node (h16) at ({sqrt(675)/2}, -15/2) {};
  \node (h17) at ({sqrt(108)}, -11) {};
  \node (h18) at ({sqrt(108)}, -12) {};
  \node (h19) at ({sqrt(507)/2}, -25/2) {};
  \node (h20) at ({sqrt(147)}, -12) {}; 
  \node (h21) at ({sqrt(192)}, -9) {};
  \node (h22) at ({sqrt(867)/2}, -19/2) {};
  \node (h23) at ({sqrt(867)/2}, -21/2) {};
  \node (h24) at ({sqrt(192)}, -11) {}; 
  \node (h25) at ({sqrt(363)/2}, -21/2) {};
  \node (h26) at ({sqrt(75)}, -11) {};   
  \node (h27) at ({sqrt(75)}, -12) {}; 
  \node (h28) at ({sqrt(363)/2}, -25/2) {};
  \node (h29) at ({sqrt(507)/2}, -27/2) {};
  \node (h30) at ({sqrt(147)}, -14) {};
  \node (h31) at ({sqrt(675)/2}, -27/2) {};   \node (h32) at ({sqrt(675)/2}, -25/2) {};   \node (h33) at ({sqrt(192)}, -12) {};
  \node (h34) at ({sqrt(867)/2}, -25/2) {};   \node (h35) at ({sqrt(867)/2}, -27/2) {}; 
  \node (h36) at ({sqrt(192)}, -14) {};
  \node (h37) at ({sqrt(108)}, -14) {};
  \node (h38) at ({sqrt(108)}, -15) {};
  \node (h39) at ({sqrt(507)/2}, -31/2) {}; 
  \node (h40) at ({sqrt(147)}, -15) {};

  \draw (z) -- (h0);
  \draw (h0) -- (h1);
  \draw (h1) -- (h2);
  \draw (h2) -- (h3);
  \draw (h3) -- (h4);
  \draw (h4) -- (z);
  \draw (h3) -- (h5);  
  \draw (h5) -- (h6);
  \draw (h6) -- (h7);
  \draw (h7) -- (h8);
  \draw (h8) -- (h2);
  \draw (h8) -- (h9);  
  \draw (h9) -- (h10);
  \draw (h10) -- (h11);
  \draw (h11) -- (h12);
  \draw (h12) -- (h7);
  \draw (h5) -- (h13); 
  \draw (h13) -- (h14);  
  \draw (h14) -- (h15);
  \draw (h15) -- (h16);
  \draw (h16) -- (h6);
  \draw (h9) -- (h17);
  \draw (h17) -- (h18);
  \draw (h18) -- (h19);
  \draw (h19) -- (h20); 
  \draw (h20) -- (h10);  
  \draw (h12) -- (h21);
  \draw (h21) -- (h22);
  \draw (h22) -- (h23);
  \draw (h23) -- (h24);
  \draw (h24) -- (h11);
  \draw (h17) -- (h25);
  \draw (h25) -- (h26);
  \draw (h26) -- (h27);
  \draw (h27) -- (h28);  
  \draw (h28) -- (h18);
  \draw (h19) -- (h29);
  \draw (h29) -- (h30);
  \draw (h30) -- (h31);
  \draw (h31) -- (h32);  
  \draw (h32) -- (h20); 
  \draw (h32) -- (h33);
  \draw (h33) -- (h34);  
  \draw (h34) -- (h35); 
  \draw (h35) -- (h36);  
  \draw (h36) -- (h31);
  \draw (h29) -- (h37);
  \draw (h37) -- (h38);
  \draw (h38) -- (h39);
  \draw (h39) -- (h40);
  \draw (h40) -- (h30);  

  \node[draw=none, fill=none] at ({sqrt(363)/2},-8.5) {$L_1$};
  \node[draw=none, fill=none] at ({sqrt(147)},-7) {$L_1$}; 
  \node[draw=none, fill=none] at ({sqrt(192)},-10) {$L_1$};
  \node[draw=none, fill=none] at ({sqrt(192)},-13) {$L_1$};   
  \node[draw=none, fill=none] at ({sqrt(363)/2},-11.5) {$L_1$};
  \node[draw=none, fill=none] at ({sqrt(507)/2},-14.5) {$L_1$};   
  \node[draw=none, fill=none] at ({sqrt(147)},-10) {$A_3$};
  \node[draw=none, fill=none] at ({sqrt(147)},-13) {$A_3$};      
  \node[draw=none, fill=none] at ({sqrt(507)/2},-8.5) {$A_3$};
  \node[draw=none, fill=none] at ({sqrt(507)/2},-11.5) {$A_3$}; 
  \node[draw=none, fill=none] at ({sqrt(507)/2},-16) {$h=10$}; 

  \node[draw=none, fill=none] at (18, -12) {$\dots\dots $};   
\end{tikzpicture}
\caption{Minimum graphs in $\mathcal{CH}\mathcal{S}_h$, with $h$ being even.}\label{figure3}
\end{figure}
\begin{figure}[H]

\begin{tikzpicture}[scale=0.35, every node/.style={circle, draw, fill=black!50, inner sep=1pt}]
  \node (v) at (0,0) {};
  \node (e0) at (0,-1) {};
  \node (e1) at ({sqrt(3)/2}, -3/2) {};
  \node (e2) at ({sqrt(3)}, -1) {};
  \node (e3) at ({sqrt(3)}, 0) {};
  \node (e4) at ({sqrt(3)/2}, 1/2) {};
  \node (e5) at ({sqrt(27)/2}, 1/2) {};
  \node (e6) at ({sqrt(12)}, 0) {};
  \node (e7) at ({sqrt(12)}, -1) {};
  \node (e8) at ({sqrt(27)/2}, -3/2) {};
  \node (e9) at ({sqrt(27)/2}, 3/2) {};
  \node (e10) at ({sqrt(12)}, 2) {};
  \node (e11) at ({sqrt(75)/2}, 3/2) {};
  \node (e12) at ({sqrt(75)/2}, 1/2) {};

  \draw (v) -- (e0);
  \draw (e0) -- (e1);
  \draw (e1) -- (e2);
  \draw (e2) -- (e3);
  \draw (e3) -- (e4);
  \draw (e4) -- (v);
  \draw (e3) -- (e5);  
  \draw (e5) -- (e6);
  \draw (e6) -- (e7);
  \draw (e7) -- (e8);
  \draw (e8) -- (e2);
  \draw (e5) -- (e9); 
  \draw (e9) -- (e10);  
  \draw (e10) -- (e11);
  \draw (e11) -- (e12);
  \draw (e12) -- (e6);  

  \node[draw=none, fill=none] at ({sqrt(3)/2},-0.5) {$L_1$};
  \node[draw=none, fill=none] at ({sqrt(12)},1) {$L_1$}; 
  \node[draw=none, fill=none] at ({sqrt(27)/2},-0.5) {$A_2$};
  \node[draw=none, fill=none] at ({sqrt(27)/2},-4) {$h=3$}; 

  \node (u) at ({sqrt(75)},0) {};
  \node (f0) at ({sqrt(75)},-1) {};
  \node (f1) at ({sqrt(363)/2}, -3/2) {};
  \node (f2) at ({sqrt(108)}, -1) {};
  \node (f3) at ({sqrt(108)}, 0) {};
  \node (f4) at ({sqrt(363)/2}, 1/2) {};
  \node (f5) at ({sqrt(507)/2}, 1/2) {};
  \node (f6) at ({sqrt(147)}, 0) {};
  \node (f7) at ({sqrt(147)}, -1) {};
  \node (f8) at ({sqrt(507)/2}, -3/2) {};
  \node (f9) at ({sqrt(507)/2}, -5/2) {};
  \node (f10) at ({sqrt(147)}, -3) {};
  \node (f11) at ({sqrt(675)/2}, -5/2) {};
  \node (f12) at ({sqrt(675)/2}, -3/2) {}; 
  \node (f13) at ({sqrt(507)/2}, 3/2) {};
  \node (f14) at ({sqrt(147)}, 2) {};
  \node (f15) at ({sqrt(675)/2}, 3/2) {};
  \node (f16) at ({sqrt(675)/2}, 1/2) {};
  \node (f17) at ({sqrt(192)}, -1) {};
  \node (f18) at ({sqrt(867)/2}, -3/2) {};
  \node (f19) at ({sqrt(867)/2}, -5/2) {};
  \node (f20) at ({sqrt(192)}, -3) {};

  \draw (u) -- (f0);
  \draw (f0) -- (f1);
  \draw (f1) -- (f2);
  \draw (f2) -- (f3);
  \draw (f3) -- (f4);
  \draw (f4) -- (u);
  \draw (f3) -- (f5);  
  \draw (f5) -- (f6);
  \draw (f6) -- (f7);
  \draw (f7) -- (f8);
  \draw (f8) -- (f2);
  \draw (f8) -- (f9);  
  \draw (f9) -- (f10);
  \draw (f10) -- (f11);
  \draw (f11) -- (f12);
  \draw (f12) -- (f7);
  \draw (f5) -- (f13); 
  \draw (f13) -- (f14);  
  \draw (f14) -- (f15);
  \draw (f15) -- (f16);
  \draw (f16) -- (f6);
  \draw (f12) -- (f17);
  \draw (f17) -- (f18);
  \draw (f18) -- (f19);
  \draw (f19) -- (f20);
  \draw (f20) -- (f11); 

  \node[draw=none, fill=none] at ({sqrt(363)/2},-0.5) {$L_1$};
  \node[draw=none, fill=none] at ({sqrt(147)},1) {$L_1$}; 
  \node[draw=none, fill=none] at ({sqrt(192)},-2) {$L_1$};   
  \node[draw=none, fill=none] at ({sqrt(147)},-2) {$A_2$};       
  \node[draw=none, fill=none] at ({sqrt(507)/2},-0.5) {$A_3$};
  \node[draw=none, fill=none] at ({sqrt(507)/2},-4) {$h=5$}; 

  \node (w) at (0,-8) {};
  \node (g0) at (0,-9) {};
  \node (g1) at ({sqrt(3)/2}, -19/2) {};
  \node (g2) at ({sqrt(3)}, -9) {};
  \node (g3) at ({sqrt(3)}, -8) {};
  \node (g4) at ({sqrt(3)/2}, -15/2) {};
  \node (g5) at ({sqrt(27)/2}, -15/2) {};
  \node (g6) at ({sqrt(12)}, -8) {};
  \node (g7) at ({sqrt(12)}, -9) {};
  \node (g8) at ({sqrt(27)/2}, -19/2) {};
  \node (g9) at ({sqrt(27)/2}, -21/2) {};
  \node (g10) at ({sqrt(12)}, -11) {};
  \node (g11) at ({sqrt(75)/2}, -21/2) {};
  \node (g12) at ({sqrt(75)/2}, -19/2) {}; 
  \node (g13) at ({sqrt(27)/2}, -13/2) {};
  \node (g14) at ({sqrt(12)}, -6) {};
  \node (g15) at ({sqrt(75)/2}, -13/2) {};
  \node (g16) at ({sqrt(75)/2}, -15/2) {};
  \node (g17) at ({sqrt(27)}, -9) {};
  \node (g18) at ({sqrt(147)/2}, -19/2) {}; 
  \node (g19) at ({sqrt(147)/2}, -21/2) {};
  \node (g20) at ({sqrt(27)}, -11) {}; 
  \node (g21) at ({sqrt(3)}, -11) {};
  \node (g22) at ({sqrt(3)}, -12) {};  
  \node (g23) at ({sqrt(12)}, -12) {};
  \node (g24) at ({sqrt(27)/2}, -25/2) {}; 
  \node (g25) at ({sqrt(3)/2}, -21/2) {};
  \node (g26) at (0, -11) {};
  \node (g27) at (0, -12) {};
  \node (g28) at ({sqrt(3)/2}, -25/2) {};
  
  \draw (w) -- (g0);
  \draw (g0) -- (g1);
  \draw (g1) -- (g2);
  \draw (g2) -- (g3);
  \draw (g3) -- (g4);
  \draw (g4) -- (w);
  \draw (g3) -- (g5);  
  \draw (g5) -- (g6);
  \draw (g6) -- (g7);
  \draw (g7) -- (g8);
  \draw (g8) -- (g2);
  \draw (g8) -- (g9);  
  \draw (g9) -- (g10);
  \draw (g10) -- (g11);
  \draw (g11) -- (g12);
  \draw (g12) -- (g7);
  \draw (g5) -- (g13); 
  \draw (g13) -- (g14);  
  \draw (g14) -- (g15);
  \draw (g15) -- (g16);
  \draw (g16) -- (g6);  
  \draw (g12) -- (g17);  
  \draw (g17) -- (g18);
  \draw (g18) -- (g19);
  \draw (g19) -- (g20);
  \draw (g20) -- (g11);  
  \draw (g9) -- (g21);
  \draw (g21) -- (g22);
  \draw (g22) -- (g24);
  \draw (g23) -- (g24);  
  \draw (g23) -- (g10);
  \draw (g21) -- (g25);
  \draw (g25) -- (g26);
  \draw (g26) -- (g27);  
  \draw (g27) -- (g28);
  \draw (g28) -- (g22);  

  \node[draw=none, fill=none] at ({sqrt(3)/2},-8.5) {$L_1$};
  \node[draw=none, fill=none] at ({sqrt(12)},-7) {$L_1$};
  \node[draw=none, fill=none] at ({sqrt(3)/2},-11.5) {$L_1$}; 
  \node[draw=none, fill=none] at ({sqrt(27)},-10) {$L_1$};         
  \node[draw=none, fill=none] at ({sqrt(12)},-10) {$A_3$};       
  \node[draw=none, fill=none] at ({sqrt(27)/2},-8.5) {$A_3$};
  \node[draw=none, fill=none] at ({sqrt(27)/2},-11.5) {$A_2$};  
  \node[draw=none, fill=none] at ({sqrt(27)/2},-15) {$h=7$}; 

  \node (z) at ({sqrt(75)},-8) {};
  \node (h0) at ({sqrt(75)},-9) {};
  \node (h1) at ({sqrt(363)/2}, -19/2) {};
  \node (h2) at ({sqrt(108)}, -9) {};
  \node (h3) at ({sqrt(108)}, -8) {};
  \node (h4) at ({sqrt(363)/2}, -15/2) {};
  \node (h5) at ({sqrt(507)/2}, -15/2) {};
  \node (h6) at ({sqrt(147)}, -8) {};
  \node (h7) at ({sqrt(147)}, -9) {};
  \node (h8) at ({sqrt(507)/2}, -19/2) {};
  \node (h9) at ({sqrt(507)/2}, -21/2) {};
  \node (h10) at ({sqrt(147)}, -11) {};
  \node (h11) at ({sqrt(675)/2}, -21/2) {};
  \node (h12) at ({sqrt(675)/2}, -19/2) {}; 
  \node (h13) at ({sqrt(507)/2}, -13/2) {};
  \node (h14) at ({sqrt(147)}, -6) {};
  \node (h15) at ({sqrt(675)/2}, -13/2) {};
  \node (h16) at ({sqrt(675)/2}, -15/2) {};
  \node (h17) at ({sqrt(108)}, -11) {};
  \node (h18) at ({sqrt(108)}, -12) {};
  \node (h19) at ({sqrt(507)/2}, -25/2) {};
  \node (h20) at ({sqrt(147)}, -12) {}; 
  \node (h21) at ({sqrt(192)}, -9) {};
  \node (h22) at ({sqrt(867)/2}, -19/2) {};
  \node (h23) at ({sqrt(867)/2}, -21/2) {};
  \node (h24) at ({sqrt(192)}, -11) {}; 
  \node (h25) at ({sqrt(363)/2}, -21/2) {};
  \node (h26) at ({sqrt(75)}, -11) {};   
  \node (h27) at ({sqrt(75)}, -12) {}; 
  \node (h28) at ({sqrt(363)/2}, -25/2) {};
  \node (h29) at ({sqrt(507)/2}, -27/2) {};
  \node (h30) at ({sqrt(147)}, -14) {};
  \node (h31) at ({sqrt(675)/2}, -27/2) {};   \node (h32) at ({sqrt(675)/2}, -25/2) {};   \node (h33) at ({sqrt(192)}, -12) {};
  \node (h34) at ({sqrt(867)/2}, -25/2) {};   \node (h35) at ({sqrt(867)/2}, -27/2) {}; 
  \node (h36) at ({sqrt(192)}, -14) {};

  \draw (z) -- (h0);
  \draw (h0) -- (h1);
  \draw (h1) -- (h2);
  \draw (h2) -- (h3);
  \draw (h3) -- (h4);
  \draw (h4) -- (z);
  \draw (h3) -- (h5);  
  \draw (h5) -- (h6);
  \draw (h6) -- (h7);
  \draw (h7) -- (h8);
  \draw (h8) -- (h2);
  \draw (h8) -- (h9);  
  \draw (h9) -- (h10);
  \draw (h10) -- (h11);
  \draw (h11) -- (h12);
  \draw (h12) -- (h7);
  \draw (h5) -- (h13); 
  \draw (h13) -- (h14);  
  \draw (h14) -- (h15);
  \draw (h15) -- (h16);
  \draw (h16) -- (h6);
  \draw (h9) -- (h17);
  \draw (h17) -- (h18);
  \draw (h18) -- (h19);
  \draw (h19) -- (h20); 
  \draw (h20) -- (h10);  
  \draw (h12) -- (h21);
  \draw (h21) -- (h22);
  \draw (h22) -- (h23);
  \draw (h23) -- (h24);
  \draw (h24) -- (h11);
  \draw (h17) -- (h25);
  \draw (h25) -- (h26);
  \draw (h26) -- (h27);
  \draw (h27) -- (h28);  
  \draw (h28) -- (h18);
  \draw (h19) -- (h29);
  \draw (h29) -- (h30);
  \draw (h30) -- (h31);
  \draw (h31) -- (h32);  
  \draw (h32) -- (h20); 
  \draw (h32) -- (h33);
  \draw (h33) -- (h34);  
  \draw (h34) -- (h35); 
  \draw (h35) -- (h36);  
  \draw (h36) -- (h31);

  \node[draw=none, fill=none] at ({sqrt(363)/2},-8.5) {$L_1$};
  \node[draw=none, fill=none] at ({sqrt(147)},-7) {$L_1$}; 
  \node[draw=none, fill=none] at ({sqrt(192)},-10) {$L_1$};
  \node[draw=none, fill=none] at ({sqrt(192)},-13) {$L_1$};   
  \node[draw=none, fill=none] at ({sqrt(363)/2},-11.5) {$L_1$};
  \node[draw=none, fill=none] at ({sqrt(147)},-10) {$A_3$};
  \node[draw=none, fill=none] at ({sqrt(147)},-13) {$A_2$};      
  \node[draw=none, fill=none] at ({sqrt(507)/2},-8.5) {$A_3$};
  \node[draw=none, fill=none] at ({sqrt(507)/2},-11.5) {$A_3$}; 
  \node[draw=none, fill=none] at ({sqrt(507)/2},-15) {$h=9$}; 

  \node[draw=none, fill=none] at (18, -12) {$\dots\dots $};   
\end{tikzpicture}
\caption{Minimum graphs in $\mathcal{CH}\mathcal{S}_h$, with $h$ being odd.}\label{figure4}
\end{figure}
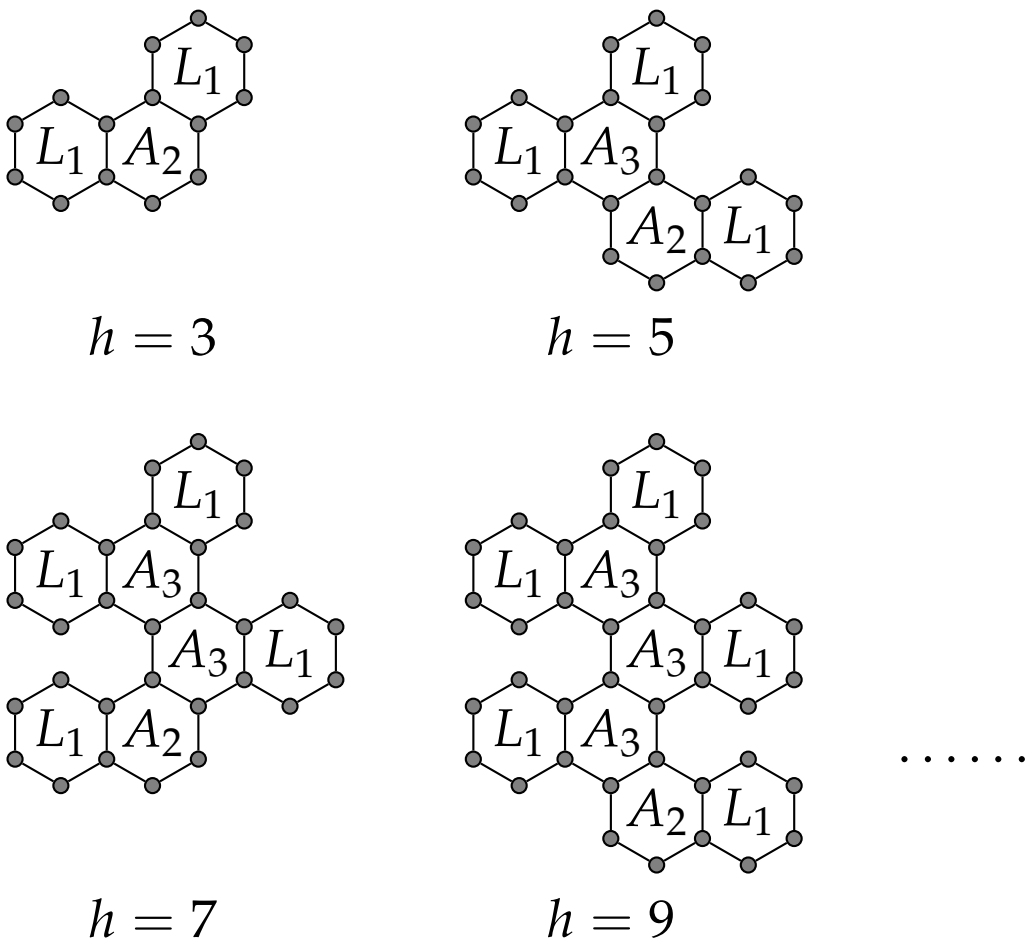

\begin{Remark}\label{remark2}
{By Theorem \emph{\ref{theorem3.11}}, the graphs in $\mathcal{CH}\mathcal{S}_h$ attaining the minimum value of $EU$} satisfy the following conditions\emph{:}
\begin{align}
\begin{cases}
a_{2}=l_{2}=0, a_3=\dfrac{h-2}{2} &\mbox{ for  } h \mbox{ is even} \\[2mm]
a_2=1, l_{2}=0, a_3=\dfrac{h-3}{2} &\mbox{ for } h \mbox{ is odd.}
\end{cases}\nonumber
\end{align}
For the two extremal graphs corresponding to the above two cases, see Figure \emph{\ref{figure3}} and Figure \emph{\ref{figure4}}.
\end{Remark}

\vspace{-6pt}

\vspace{6pt}
\authorcontributions{Conceptualization, J.H. and C.X.; methodology, G.L.; writing---original draft preparation, J.H. and C.X.; writing---review and editing, C.X.; funding acquisition, C.X. and G.L. All authors have read and agreed to the published version of the manuscript.}

\funding{This research was funded by the Doctoral Scientific Research Funds of Inner Mongolia Minzu University (BSZ013, BSZ014, BS643), the Natural Science Foundations of Inner Mongolia Autonomous Region (2025MS01023, 2026MS0655), and the Foundation of Basic Scientific Research of Colleges and Universities directly under the Inner Mongolia Autonomous Region (GXKY25Z014).}

\dataavailability{{The original contributions presented in this study are included in the article. Further inquiries can be directed to the corresponding author.}}

\acknowledgments{We thank the reviewers for their valuable suggestions.}

\conflictsofinterest{The authors declare no conflicts of interest.} 


\begin{adjustwidth}{-\extralength}{0cm}

\reftitle{References}

\PublishersNote{}
\end{adjustwidth}
\end{document}